\documentclass[11pt]{amsart}
\usepackage[T1]{fontenc}
\usepackage{lmodern,amsmath,amscd,amsthm,amsfonts, amssymb,amsxtra,mathrsfs,enumerate,relsize,mathtools}
\usepackage{calrsfs}
\CDat
\usepackage{tikz-cd}
\usepackage[margin=1.15in]{geometry}
\usepackage[colorlinks=true,linkcolor=blue,citecolor=blue,urlcolor=blue]{hyperref}
\hypersetup{linktoc=all,pdftitle={The metastable theory of Poincaré thickenings},pdfauthor={John R. Klein},pdfsubject={Draft for author review}}
\newtheorem{theorem}{Theorem}[section]
\newtheorem{maintheorem}{Theorem}

\newtheorem{bigcor}[maintheorem]{Corollary}

\newtheorem{proposition}[theorem]{Proposition}
\newtheorem{lemma}[theorem]{Lemma}
\newtheorem{corollary}[theorem]{Corollary}
\newtheorem{addendum}[theorem]{Addendum}
\theoremstyle{definition}
\newtheorem{definition}[theorem]{Definition}
\newtheorem{remark}[theorem]{Remark}

\newcommand{\Sph}{\mathbb S}
\newcommand{\Sp}{\mathrm{Sp}}
\newcommand{\Map}{\operatorname{Map}}
\newcommand{\map}{\operatorname{map}}
\newcommand{\hofib}{\operatorname{hofib}}

\newcommand{\Sec}{\operatorname{Sec}}
\newcommand{\pd}{\mathrm{pd}}
\newcommand{\diff}{\mathrm{diff}}
\newcommand{\Real}{\mathcal M}
\newcommand{\Quad}{\mathcal Q}
\newcommand{\D}{\mathbb D}
\newcommand{\Su}{S}
\newcommand{\eps}{\epsilon}
\newcommand{\Eq}{\operatorname{Eq}}

\newcommand{\cofib}{\operatorname{cofib}}
\newcommand{\Norm}{\mathfrak n}
\newcommand{\acks}{\subsection*{Acknowledgment}}
\title{The metastable theory  of Poincaré thickenings}
\author{John R. Klein}
\address{Wayne State University, Detroit, MI 48202}
\date{\today}

\DeclareMathOperator{\Top}{Top}

\DeclareMathOperator*{\colim}{colim}
\DeclareMathOperator*{\hocolim}{hocolim}
\DeclareMathOperator*{\holim}{holim}

\begin{document}
\begin{abstract}
Given a stable spherical fibration over a finite complex, we ask whether it is the stable tangent fibration of a Poincar\'e thickening of prescribed dimension. In a metastable range we exhibit a complete obstruction and, when it vanishes, describe the homotopy fiber of the stabilization map. As an application we obtain an existence obstruction for embedded thickenings in a disk and an infinite loop space approximation to the space of such embeddings. We treat the smooth case in an appendix.
\end{abstract}

\def\Sp{\text{\bf Sp}}
\def\vo{\varOmega}
\def\vs{\varSigma}
\let\smsh\wedge
\let\wedge\vee
\def\flush{\flushpar}
\def\id{\text{id}}
\def\dbslash{/\!\! /}
\def\codim{\text{\rm codim\,}}
\def\:{\colon}
\def\Bbb{\mathbb}
\def\bold{\mathbf}
\def\Aut{\text{\rm Aut}}
\def\cal{\mathcal}
\def\sec{\text{\rm sec}}
\def\gda{G\text{\rm -}\delta\text{\rm -}\alpha}
\def\PDD{\text{\rm pd\,}}
\def\PD{\text{\rm P}}
\def\stableto {\,\, \mapstochar \!\!\to}

\maketitle
\setcounter{tocdepth}{1}
\tableofcontents

\section{Introduction} 
In the classical theory of thickenings one studies compact smooth manifolds with boundary, where the homotopy type of the manifold is fixed and that of its boundary is allowed to vary \cite{wallthickenings}. Replacing manifolds by Poincar\'e pairs, one arrives at the notion of a {\it Poincar\'e thickening}. In \cite[\S12]{surgery} we classified such thickenings stably in terms of their tangent spherical fibrations.

Let $K$ be a connected finite CW complex of dimension at most $k$. A \emph{Poincar\'e $n$-thickening} of $K$ is a homotopy finite Poincar\'e pair $(P,\partial P)$ of dimension $n$, equipped with a homotopy equivalence
\[
 f:K\xrightarrow{\simeq}P.
\]
We assume $k\leq n-3$ and require $\partial P\to P$ to be $(n-k-1)$-connected. The latter is the weak transversality condition of \cite{relative}.

Observe that if $P$ is an $n$-thickening of $K$, then $P\times I$ is an $(n+1)$-thickening of $K$ with the same stable tangent fibration. We stabilize by iterating this construction.

{\it When is a given stable spherical fibration over $K$ the stable tangent fibration of an $n$-thickening?}

In a metastable range we exhibit a complete obstruction and, when it vanishes, describe the homotopy fiber of stabilization. The approach taken here combines Poincar\'e embeddings with the theory of moduli spaces of suspension spectra \cite{moduli}.

\subsection{The moduli space} Let $B\cal C$ denote the classifying space of a category $\cal C$, i.e., the realization of its nerve.\footnote{In forming classifying spaces we use small spines of the categories in question.}
Let $w\mathcal P_n$ be the category of Poincar\'e pairs of dimension $n$ satisfying the above finiteness and connectivity conditions, with morphisms the weak equivalences of pairs. Let $w\!\Top$ be the category of spaces and weak equivalences and let
\[
 U:w\mathcal P_n\rightarrow w\!\Top,
 \qquad (P,\partial P)\mapsto P
\]
be the forgetful functor. Define
\[
 \mathcal T_n(K):=(K\downarrow U),
 \qquad T_n(K):=B\mathcal T_n(K).
\]
Here $(K\downarrow U)$ is the right fiber of $U$ at $K$. An object is a triple $(P,\partial P,f)$ with $f:K\xrightarrow{\simeq}P$. A morphism to $(P',\partial P',f')$ is a weak equivalence of pairs $g:(P,\partial P)\to(P',\partial P')$ such that $g\circ f=f'$.
We call $T_n(K)$ the {\it moduli space} of Poincar\'e $n$-thickenings of $K$. Two thickenings are {\it concordant} if they lie in the same path component of $T_n(K)$.

In \S\ref{sec:recognition} we provide an alternative model $B_n(K)$ of $T_n(K)$.

\subsection{Stabilization}
Let $I=[0,1]$ be the unit interval. The  {\it suspension map}
\[
 T_n(K)\rightarrow T_{n+1}(K)
\]
is induced by the operation
$
 (P,\partial P)\mapsto
 (P\times I,\ \partial(P\times I))
$,
where $\partial(P\times I) = (\partial P\times I)\cup(P\times\partial I)$.
Set  
\[
T_\infty(K) = \hocolim_{n} T_n(K),
\]
where the structure maps are suspension. The evident map
\[
T_n(K) \to T_\infty(K)
\]
is called the {\it stabilization map.}

The inverse of the Spivak normal fibration of a thickening defines its {\it stable tangent invariant}\footnote{In other papers we used the Spivak normal fibration. The two conventions differ by inversion and the distinction is merely a matter of taste.}
\[
 \theta_n:T_n(K)\rightarrow\map(K,BG),
\]
where $BG$ classifies stable spherical fibrations, taken here to have virtual dimension zero. The maps $\theta_n$ commute with suspension and the induced map
\[
 T_\infty(K)\rightarrow\map(K,BG)
\]
is a homotopy equivalence (Corollary \ref{cor:stable}). On path components this was proved in \cite[lem.~12.2 and cor.~12.5]{surgery}.

Fix a stable spherical fibration $\xi:K\to BG$, and let
\[
 T_n(K;\xi)=\hofib_\xi(\theta_n)
\]
denote the homotopy fiber of $\theta_n$ at the basepoint $\xi \in \map(K,BG)$. A point of $T_n(K;\xi)$ consists of a thickening together with a path from its stable tangent invariant to $\xi$. By the stable classification, it is also the homotopy fiber of $T_n(K)\to T_\infty(K)$ at
any point of $T_\infty(K)$ with stable tangent fibration $\xi$.

Let $\varepsilon:K\to BG$ denote the constant map classifying the trivial stable spherical fibration. We write
\[
 T_n^{\mathrm{fr}}(K):=T_n(K;\varepsilon)
\]
for the space of {\it stably framed thickenings}. Its points are thickenings equipped with a stable tangent trivialization.

\subsection{The main result}
Fix a basepoint $\ast\in K$. Then there is a topological group $H$ and a based weak homotopy equivalence $BH\simeq K$, i.e., 
 $H$ is a 
topological group model for the loop space $\Omega K$. We may assume that the underlying space of $H$ is a CW complex \cite[\S2, p.~429]{dualizing}.
These choices are fixed throughout the paper. 

Let 
\[
D_H = \Bbb S[H]^{hH}
\]
denote the \emph{dualizing spectrum} of $H$ \cite{dualizing}; this  is a spectrum with naive $H$-action (cf.~\S\ref{sec:coefficient}). Let $L=S^{\xi_n}$ be the 
sphere spectrum with $H$-action associated to $\xi$, shifted to dimension $n$. Its unreduced Borel construction $EH\times_HL\to BH\simeq K$ is a parametrized spectrum representing the stable spherical fibration $\xi_n$; see \cite[rem.~1.1]{dualizing}. Set
\begin{equation}\label{eq:C}
 C=D_H\smsh L,
 \qquad
 \Quad_H(C)=\Map_H(C,C\smsh C),
\end{equation}
where $\Map_H$ denotes the derived mapping spectrum of spectra with $H$-action. 
We call $C$ the \emph{twisted dualizing spectrum} associated with $\xi_n$.
The self-map of $C\smsh C$ that switches factors equips $\Quad_H(C)$ with an involution.
Let 
\[
\Quad_H(C)_{hC_2}
\]
denote the homotopy orbit spectrum of the cyclic group of order two $C_2$ acting on $\Quad_H(C)$.

\begin{maintheorem}\label{thm:main}
Assume $n\geq6$, $k\leq n-3$, and $2n-3k-3\geq0$. There is a canonically defined obstruction
\begin{equation}\label{eq:existenceobstruction}
 o_n(\xi)\in\pi_{-1}\bigl(\Quad_H(C)_{hC_2}\bigr)
\end{equation}
whose vanishing is necessary and sufficient for $T_n(K;\xi)$ to be non-empty. When it vanishes, a choice of basepoint $\beta\in T_n(K;\xi)$ determines a based $(2n-3k-3)$-connected map
\begin{equation}\label{eq:target}
 T_n(K;\xi)\rightarrow
 \Omega^\infty\bigl(\Quad_H(C)_{hC_2}\bigr).
\end{equation}
\end{maintheorem}
We construct $o_n(\xi)$ in \S\ref{sec:realization} and complete the proof of Theorem \ref{thm:main} in \S\ref{sec:conclusion}. Briefly, the class $o_n(\xi)$ is represented by the $H$-equivariant connecting map
\[
\delta_C:C\to\Sigma(C\smsh C)_{hC_2}
\]
obtained by applying \cite[def.~3.1]{moduli} objectwise to spectra with $H$-action. To describe this map, recall the norm sequence for $C\smsh C$
\begin{equation}\label{eq:normsequence}
 (C\smsh C)_{hC_2}\xrightarrow{N}(C\smsh C)^{hC_2}
 \rightarrow(C\smsh C)^{tC_2}
 \xrightarrow{\partial}\Sigma(C\smsh C)_{hC_2}.
\end{equation}
Here $N$ is the norm map, the {\it Tate spectrum} $(C\smsh C)^{tC_2}$ is its homotopy cofiber, and $\partial$ is the Barratt-Puppe connecting map. The {\it Tate diagonal} $\delta_C^\flat$ constructed in \cite[\S10]{moduli} provides a factorization
\[
 \delta_C:C\xrightarrow{\delta_C^\flat}(C\smsh C)^{tC_2}
 \xrightarrow{\partial}\Sigma(C\smsh C)_{hC_2},
\]
see \cite[cor.~10.3]{moduli}. All maps in this construction are $H$-equivariant with respect to the diagonal $H$-action on $C\smsh C$.

 The basepoint $\beta \in T_n(K;\xi)$ supplies an equivariant null-homotopy of $\delta_C$. Comparing other null-homotopies with this one identifies the space
 of such null-homotopies with the infinite loop space in \eqref{eq:target}. The connectivity bound of Theorem \ref{thm:main} arises from the relative Poincar\'e embedding theorem \cite[thm.~A]{relative}.

In the smooth case we are able to improve the connectivity estimate of Theorem \ref{thm:main} by one dimension (cf.~Theorem \ref{thm:smooth}).

\subsection{Embedded thickenings} Let $D^n$ be the $n$-disk.
An {\it embedded thickening} of $K$ in  $D^n$ consists of a Poincar\'e $n$-thickening $P$ of $K$ together with a codimension zero 
Poincar\'e embedding of $P$ in $D^n$ \cite[def.~2.7]{euclidean}.
Let 
\[
ET(K,D^n)
\] be the space of Poincar\'e thickenings of $K$ embedded in the $n$-disk (see \cite[def.~2.1]{relative} and \cite[def.~2.1 and \S6]{peter}).\footnote{We use $ET$ for embedded thickenings and $E$ for codimension zero Poincar\'e embeddings, whose boundary data are prescribed; cf.~\cite[\S2.5]{compression}. When $K$ is a Poincar\'e duality  space, $ET(K,D^n)$ is the space of Poincar\'e embeddings of $K$ in positive codimension.} An embedded thickening has a preferred stable tangent trivialization, so forgetting the embedding data defines a map
\[
 ET(K,D^n)\rightarrow T_n^{\mathrm{fr}}(K).
\]
For a based space $X$ we write $QX=\Omega^\infty\Sigma^\infty X$ and $D_2X=(X\smsh X)_{hC_2}$. For a spectrum $E$, we similarly write $D_2E=(E\smsh E)_{hC_2}$.

\begin{maintheorem}\label{thm:embedded}
Assume $n\geq6$, $k\leq n-3$, and $2n-3k-4\geq0$, and set $C=\Sigma^nD_H$. There is a map of spectra
\[
 \lambda:\Quad_H(C)_{hC_2}
 \rightarrow\Sigma^{-n}D_2(C_{hH})
\]
and a canonically defined obstruction
\begin{equation}\label{eq:embeddedexistence}
 e_n(K)\in\pi_{-1}\hofib(\lambda)
\end{equation}
whose vanishing is necessary and sufficient for $ET(K,D^n)$ to be non-empty. When it vanishes, a choice of basepoint in $ET(K,D^n)$ determines a based $(2n-3k-4)$-connected map
\[
 ET(K,D^n)\to\Omega^\infty\hofib(\lambda).
\]
\end{maintheorem}
The obstruction is explained in \S\ref{subsec:embeddedobstruction}.

An embedded thickening $P$ determines a collapse map
\[
 S^n=D^n/\partial D^n\longrightarrow P/\partial P
\]
by collapsing the complement. More generally, a stable framing of $P$ determines a stable collapse
\[
 \alpha_P:\Sigma^\infty S^n\longrightarrow\Sigma^\infty(P/\partial P);
\]
see \eqref{eq:canonicalcollapse}. For the framing induced by an embedding, this is the stabilization of the preceding map.

\begin{remark}
Choose an embedded thickening, and let $\beta\in T_n^{\mathrm{fr}}(K)$ denote its underlying framed thickening. The composite of the based map \eqref{eq:target}, for $\xi=\varepsilon$, with $\Omega^\infty\lambda$ represents, up to sign, the stable Hopf invariant of the collapse. The chosen embedding supplies the preferred null-homotopy at $\beta$.
\end{remark}

\subsubsection{The closed Poincar\'e case} Suppose $M$ is a Poincar\'e duality space of dimension $m$. Let $\nu$ be its stable Spivak normal fibration; our convention here is that its fibers are homotopy $(-m)$-spherical. Let $M^\nu$ be the Thom spectrum of $\nu$, and let $\sigma$ be the sign representation of $C_2$. Put
\[
 W_n(M)=\bigl(S^{n\sigma}\smsh\cofib(M^{2\nu}\xrightarrow{\Delta_\nu}M^{\nu}\smsh M^{\nu})\bigr)_{hC_2}.
\]
Here, $\Delta_\nu$ is the Thomification of the diagonal $\Delta:M\to M\times M$ with respect to $2\nu=\Delta^*(\nu \times \nu)$.
The involution on $M^{2\nu}$ is induced by interchanging the summands $\nu + \nu  = 2\nu$ 
and  on $M^\nu\smsh M^\nu$ it permutes the smash factors. Lastly, $S^{n\sigma}$ is the one-point compactification of $n$ copies of $\sigma$.

\begin{bigcor}\label{cor:embeddedclosed}
Assume the hypotheses of Theorem \ref{thm:embedded} with $K=M$ and $k=m$. Then there is a preferred weak equivalence of spectra
\[
W_n(M) \simeq \Sigma\hofib(\lambda)\, .
\]
In particular, the obstruction $e_n(M)$ lies in $\pi_0W_n(M)$. It vanishes if and only if $M$ admits a codimension $n-m$ Poincar\'e embedding in $D^n$. A choice of embedding determines a based $(2n-3m-4)$-connected map
\[
 ET(M,D^n)\rightarrow\Omega^\infty\Sigma^{-1}W_n(M).
\]
\end{bigcor}
The proof is given in \S\ref{sec:embedded}.

\subsection{Remarks on our approach}
We will prove Theorem \ref{thm:main} by constructing maps
\begin{equation}\label{eqn:approach}
 T_n(K;\xi)\xrightarrow{\rho}\Real_H(C)
 \rightarrow\Sec_H(S_2C\to C),
\end{equation}
where $\Real_H(C)$ is the moduli space of based spaces with $H$-action whose suspension spectrum is identified with $C = D_H \smsh L$. Here $S_2C\to C$ is the map between the first two nontrivial stages of the Goodwillie tower of the homotopy functor $\Sigma^\infty\Omega^\infty$, evaluated at $C$ \cite{moduli}. The section space on the right may be identified with the space of null-homotopies of the map $\delta_C\: C\to\Sigma(C\smsh C)_{hC_2}$. This connecting map represents $o_n(\xi)$.

The {\it boundary-suspension map} $\rho$ is described in Definition \ref{def:boundarysuspension}.
The idea is as follows. Let $(P,\partial P)$ represent a point of $T_n(K;\xi)$. Let $\partial\tilde P$ be the \emph{thick homotopy fiber} of $\partial P\to P$. That is, after identifying $P\simeq K\simeq BH$, we set
\[
 \partial\tilde P=EH\times_{BH}\partial P,
\]
where $EH\to BH$ is the universal principal bundle. The displayed space is its pullback along $\partial P\to BH$. 
The thick fiber is a model of the usual homotopy fiber equipped with the $H$-action inherited from $EH$. Its Borel construction recovers $\partial P\to P$ up to homotopy; see \cite[p.~123]{dualizingII}.
Let $S\partial\tilde P$ denote the unreduced suspension of $\partial\tilde P$. Poincar\'e duality for the pair $(P,\partial P)$, together with the specified tangent identification, provides an $H$-equivariant equivalence
\[
 \Sigma^\infty\Su\partial\tilde P\simeq C.
\]
This defines the corresponding point of $\Real_H(C)$.
The relative Poincar\'e embedding theorem \cite[thm.~A]{relative}, together with the compression argument of Proposition \ref{prop:rhoPD}, implies that $\rho$ is $(2n-3k-3)$-connected.

The second map of \eqref{eqn:approach} is the quadratic realization map of \cite[thms.~B, C and \S\S4,6]{moduli}, extended here to spaces and spectra with $H$-action. Recall that the quadratic layer of the Goodwillie tower of $\Sigma^\infty\Omega^\infty$ at $C$ is $(C\smsh C)_{hC_2}$, where $C_2$ interchanges the factors. By Theorem \ref{thm:realization} the second map is $(3r+2-d)$-connected. In the case at hand $r=n-k-1$ and $d=n$, so that $3r+2-d=2n-3k-1$. It is therefore the connectivity of $\rho$ which determines the range in Theorem \ref{thm:main}.

In this range both maps are onto on path components. The existence assertion follows, since a section amounts to a null-homotopy of $\delta_C$. Once $\beta$ is chosen, the section space is identified with the space in \eqref{eq:target}.

In the case of Theorem \ref{thm:embedded} we are led to a lifting problem for the diagram of spectra \eqref{eqn:natural-construction}. The obstruction to finding a lift is $e_n(K)$. Combining \eqref{eq:unbasedcomparison} with the compression theorem and the stable Hopf invariant estimate \cite{compression,normalinvariants,stablehopf}, we construct a $(2n-3k-4)$-connected map from $ET(K,D^n)$ to the space of lifts. A choice of embedded thickening identifies the latter, up to homotopy, with $\Omega^\infty\hofib(\lambda)$.

\acks
The smooth version of Theorem \ref{thm:main} (Theorem \ref{thm:smooth}) was conjectured by Bruce Williams in the spring of 2005. Shortly thereafter, I was able to sketch a proof of the conjecture using the tools of Weiss' orthogonal calculus \cite{weiss}. However, that sketch was never written down
and I subsequently forgot how it went.

Poincar\'e thickenings in the stable range appeared in my recent work on Poincar\'e surgery \cite{surgery,nonsimplysurgery}. 
This motivated me to return to their study.

\medskip\noindent
\textit{Outline.} Section \ref{sec:preliminaries} contains preliminary material. In \S\ref{sec:coefficient} we study the twisted dualizing spectrum $C$ and the quadratic mapping spectrum $\Quad_H(C)$. Section \ref{sec:realization} concerns realizations of suspension spectra. The recognition and compression results of \S\S\ref{sec:recognition} and \ref{sec:compression} are used in \S\ref{sec:conclusion} to prove Theorem \ref{thm:main} and the stable classification. Section \ref{sec:embedded} is devoted to embedded thickenings. In Appendix \ref{sec:smooth} we treat the smooth case and compare our result with Aouina's theorem.

\section{Preliminaries}\label{sec:preliminaries}
\subsection{Spaces}
We work in the convenient category of weak Hausdorff $k$-spaces. Products and mapping spaces are given the $k$-ifications of the product and compact-open topologies, respectively; see \cite[\S2.4]{hovey}. 
The category of such spaces has a Quillen model structure in which an {\it equivalence}  is a weak homotopy equivalence, a fibration is a Serre fibration,
and a cofibration is a map possessing the left lifting property with respect to the acyclic fibrations \cite[thm.~2.4.25]{hovey}.
We use cofibrant and fibrant replacements as needed. A space or pair is \emph{homotopy finite} if it is homotopy equivalent to a finite CW complex or pair. 
Mapping spaces are understood in the derived sense, with cofibrant replacement of the source.

Every space is $r$-connected for $r\leq-2$. A $(-1)$-connected space means a non-empty space. A map $A\to B$ is $r$-connected if each of its homotopy 
fibers is $(r-1)$-connected.  A weak equivalence
is an $\infty$-connected map.

If $X @> f >> Y @< g <<  Z$ is a diagram of spaces, then its {\it homotopy fiber product} (or {\it homotopy pullback}) is 
\[
\holim(X @> f >> Y @<g << Z) := \{(x,\lambda,z) \in X\times Y^I \times Z|\, f(x) = \lambda(0), g(z) = \lambda(1)\}.
\]
Here $Y^I$ is the path space of $Y$, where $I=[0,1]$. When $f$ and $g$ are understood we often write the homotopy fiber product in the form
$X\times^h_Y Z$. A commutative square of spaces is homotopy cartesian if its initial vertex maps by a weak equivalence to the homotopy pullback of the other three vertices.

When $g$ is the inclusion of a point $y\in Y$, the homotopy fiber product is just the \emph{homotopy fiber} of $f$ at $y$, i.e.,
\[
 \hofib_y(f)=\{(x,\gamma)\in X\times Y^I\mid
 \gamma(0)=f(x),\ \gamma(1)=y\}.
\]
We write $\hofib(f)$ when $y$ is understood.

For an unbased space $X$, we write $X_+$ for the based space obtained by adjoining a disjoint basepoint to $X$. We also write
$\Su X$ for the unreduced suspension of $X$, i.e., the join $X\ast S^0$.
The latter is equipped with a basepoint from $S^0$.

\subsection{Classifying spaces of categories}\label{subsec:classifyingspaces}
Let $\mathcal C$ be a small category. Its classifying space is $B\mathcal C=|N_\bullet\mathcal C|$, where $N_\bullet\mathcal C$ is the nerve. 
There is a natural homeomorphism
\begin{equation}\label{eq:oppositeclassifying}
 B(\mathcal C^{\mathrm{op}})\cong B\mathcal C
\end{equation}
defined by reversing both the order of the morphisms and the barycentric coordinates of the standard simplex. In particular, a contravariant functor $F:\mathcal C^{\mathrm{op}}\to\mathcal D$ induces a map $B\mathcal C\to B\mathcal D$.

\subsection{Spaces over a base}\label{sec:spacesover} Let $K$ be a space.
Let $\mathcal U(K)$ be the category of spaces over $K$. An object of $\mathcal U(K)$ is a space $A$ 
equipped with a structure map $A\to K$. A morphism is a map of spaces commuting with the structure maps. 
Let $\mathcal R(K)$ be the category of retractive spaces over $K$. An object of $\mathcal R(K)$ is a space $A$
equipped with a factorization
\[
 K\xrightarrow{s}A\xrightarrow{r}K,
 \qquad rs=\operatorname{id}_K.
\]
A morphism of $\mathcal R(K)$ is a map of underlying spaces that commutes with each of the structure maps. The categories $\mathcal U(K)$ and $\mathcal R(K)$ inherit the usual Quillen model structure on spaces, with Serre fibrations: weak equivalences, fibrations and cofibrations are detected on the underlying maps of spaces; see Quillen \cite[II, \S2, prop.~6]{quillen} and Hovey \cite[\S1.1, p.~5]{hovey}.

For a map $A\to K$, its \emph{unreduced fiberwise suspension} is the double mapping cylinder
\[
 S_K A:=K\cup_{A\times\{0\}}(A\times I)\cup_{A\times\{1\}}K.
\]
Its projection to $K$ is induced by $A\to K$ and the identity on the two copies of $K$. The left and right inclusions $K\to S_K A$ are sections of this projection.

If $A\to K$ defines an object of $\mathcal U(K)$, then its fiberwise suspension, with the left inclusion as section, is an object of $\mathcal R(K)$.
This defines a functor $S_K \: \mathcal U(K) \to \mathcal R(K)$.

If $K = BH$, then for a retractive space $E\in\mathcal R(K)$, the associated based space with $H$-action is the quotient space
\[
 (EH\times_{BH} E)/EH,
\]
where $EH\times_{BH} E$ is the thick homotopy fiber of $E\to K$,
the inclusion  $EH \to  EH\times_{BH} E$  is supplied by the section $K\to E$, and the quotient is formed after cofibrant replacement.

\subsection{Spectra with group action}
By a \emph{spectrum} we mean an orthogonal spectrum. It consists of based spaces $E_j$, $j\geq0$, with continuous $O(j)$-actions and structure maps
\[
 E_j\smsh S^m\rightarrow E_{j+m},\qquad j,m\geq0,
\]
which are $(O(j)\times O(m))$-equivariant and satisfy the unit and associativity conditions; see \cite[def.~1.9 and ex.~4.4]{mmss}. A map of spectra is a sequence of equivariant maps commuting with the structure maps. The homotopy groups of $E$ are 
\[
 \pi_qE=\colim_j\pi_{q+j}(E_j),\qquad q\in\mathbb Z.
\]
A weak equivalence of spectra is a map inducing isomorphisms on its homotopy groups.

The sphere spectrum is denoted by $\Sph$. A spectrum $E$ is $r$-connected if $\pi_iE=0$ for $i\leq r$. A map of spectra is $r$-connected if it induces isomorphisms on homotopy groups in degrees less than $r$ and a surjection in degree $r$. 

Put $R=\Sph[H]=\Sigma^\infty H_+$. We regard spectra with $H$-action as left $R$-modules, with the model structure of \cite[\S1 and thm.~12.1(i)]{mmss}. 
 Inversion on $H$ identifies $R^{\mathrm{op}}$ with $R$, and therefore right $R$-modules with left $R$-modules. All smash products, mapping spaces and mapping spectra are derived. Smash products carry the diagonal action. For spectra $E$ and $F$ with $H$-action, we write $\Map_H(E,F)$ for the mapping spectrum of $R$-modules and set
\[
 [E,F]_H=\pi_0\Map_H(E,F).
\]
For based spaces $Y$ and $Z$ with $H$-action, we write $\map_H(Y,Z)$ for the space of based equivariant maps.

\begin{definition}\label{def:sectionspace}
For a map $p:E\to C$ of spectra with $H$-action, the \emph{derived space of equivariant sections} is
\[
 \Sec_H(p):=\hofib_{\operatorname{id}_C}\bigl(
 \Omega^\infty\Map_H(C,E)
 \xrightarrow{p_*}\Omega^\infty\Map_H(C,C)\bigr).
\]
A point consists of an equivariant map $s:C\to E$ and an equivariant homotopy $h:C\smsh I_+\to C$ with $h_0=ps$ and $h_1=\operatorname{id}_C$.
\end{definition}

The inequality $\dim_H E\leq d$ means that up to equivalence $E$ has an $R$-cell model with cells of degree at most $d$. A {\it compact} $R$-module is a homotopy retract of a finite cell $R$-module. We use the notation
\[
 E_{hH}=(EH)_+\smsh_H E,
 \qquad E^{hH}=\Map_H(\Sph,E)
\]
for homotopy orbits and homotopy fixed points, respectively. The action on $\Sph$ in the second expression is trivial.

\begin{remark}\label{rem:actioncategory}
The category of spectra with $H$-action is closed symmetric monoidal under smash product over $\Sph$, with diagonal $H$-action and unit $\Sph$ with trivial action. Its derived internal function spectrum $\underline{\Map}(E,F)$ has conjugation action
\[
 (h\cdot f)(e)=h\cdot f(h^{-1}\cdot e).
\]
The derived equivariant mapping spectrum is the ordinary spectrum
\[
 \Map_H(E,F)\simeq\underline{\Map}(E,F)^{hH}.
\]
The adjunction gives
\[
 \Map_H(A\smsh E,F)\simeq
 \Map_H\bigl(A,\underline{\Map}(E,F)\bigr).
\]
\end{remark}

A based space with $H$-action is \emph{$H$-homotopy finite} if it is equivariantly weakly equivalent to a space obtained from the basepoint by attaching finitely many free $H$-cells; compare \cite[\S5]{dualizing}. The Borel construction takes the basepoint to $BH$ and each free $H$-cell to an ordinary cell up to homotopy. Consequently, if $BH$ is homotopy finite, so is the Borel construction of an $H$-homotopy finite based space.

The following is a version of Wall's chain-level finiteness criterion for spectra \cite{wallII}.

\begin{lemma}\label{lem:Hfiniteness}
Suppose $BH$ is homotopy finite and $Y$ is a 1-connected based space with $H$-action. If $\Sigma^\infty Y$ is weakly equivalent to a finite cell $R$-module, then $Y$ is $H$-homotopy finite.
\end{lemma}
\begin{proof}
Let $K\simeq BH$ be a finite CW model, let $E\to K$ be the pullback of the universal principal $H$-bundle, and set $P=E\times_HY$. Then $E$
is contractible. 
The basepoint of $Y$ induces a section $K\to P$. Since $Y$ is 1-connected, $\pi_1P\cong\pi_1K=\pi$. Let $\Lambda=\mathbb Z[\pi]$ and let $A=H\Lambda$ be its Eilenberg--Mac~Lane spectrum, equipped with the map $R\to A$ induced by $H\to\pi_0H\cong\pi$. 
After replacing the section by a cofibration, let $(\tilde P,\tilde K)$ be the corresponding pair of universal covers. Then there is a cofiber sequence of free $\pi$-spaces in the based sense
\[
 \tilde K_+\longrightarrow\tilde P_+\longrightarrow\tilde P/\tilde K.
\]
With respect to the correspondence between $A$-modules and chain complexes of $\Lambda$-modules, the reduced singular complex 
$\widetilde C_\ast(\tilde P/\tilde K)$ corresponds to
\[
 A\smsh_R\Sigma^\infty Y.
\]
By hypothesis this is weakly equivalent to a finite cell $A$-module. Consequently, $\widetilde C_\ast(\tilde P/\tilde K)$ is chain homotopy equivalent to a bounded complex of finitely generated free $\Lambda$-modules.

As $K$ is finite, $C_\ast(\tilde K)$ is chain homotopy finite over $\Lambda$. By the above cofiber sequence the same is true of $C_\ast(\tilde P)$. Since $\pi$ is finitely presented, it follows from Wall's finiteness criterion \cite{wall,wallII} that $P$ is homotopy finite.

Choose a finite CW model of $P$ relative to $K$ and pull it back along $E\to K$. This gives a model of $(E\times Y,E\times\{*\})$ in which the first space is obtained from the second by attaching finitely many free $H$-cells. As
\[
 (E\times Y)/(E\times\{*\}) = E_+ \smsh Y \simeq Y,
\]
we infer that $Y$ is $H$-homotopy finite.
\end{proof}

\subsection{Poincar\'e pairs}
We use singular (co)homology with local coefficients. An \emph{orientation system} is a local system of infinite cyclic groups. A homotopy finite space $P$ is a \emph{Poincar\'e space of dimension  $m$}, where $m\geq0$, if it admits an orientation system $\mathcal O$ and a class $[P]\in H_m(P;\mathcal O)$ such that
\[
 H^i(P;\mathcal B)\xrightarrow{\ \cap[P]\ }
 H_{m-i}(P;\mathcal O\otimes\mathcal B)
\]
is an isomorphism for every integer $i$ and every local system $\mathcal B$ of abelian groups on $P$.

A homotopy finite pair $(P,\partial P)$ is a \emph{Poincar\'e pair of dimension  $m$} if $\partial P$ is a Poincar\'e space of dimension  $m-1$ and there are an orientation system $\mathcal O$ on $P$ and a class $[P]\in H_m(P,\partial P;\mathcal O)$ inducing isomorphisms
\[
 H^i(P;\mathcal B)\xrightarrow{\ \cap[P]\ }
 H_{m-i}(P,\partial P;\mathcal O\otimes\mathcal B)
\]
for every $i$ and $\mathcal B$ as above. The boundary condition is vacuous when $\partial P$ is empty. In both cases, $[P]$ is called a \emph{fundamental class}.

By the resolution of Wall's conjecture \cite[cor.~C]{kleinqinsu}, the conditions for a pair imply the remaining duality axioms. In particular, $[\partial P]=\partial_*[P]$ is a fundamental class of $\partial P$ with orientation system $\mathcal O|_{\partial P}$.

\subsection{Poincar\'e triads}\label{subsec:poincaretriads}
A \emph{Poincar\'e triad} of dimension $m$ is a Poincar\'e pair $(X,\partial X)$ of dimension $m$ together with a codimension one splitting
\[
 \partial X=\partial_0X\cup_{\partial_{01}X}\partial_1X,
 \qquad \partial_{01}X=\partial_0X\cap\partial_1X.
\]
Here $(\partial_iX,\partial_{01}X)$ are Poincar\'e pairs of dimension $m-1$, with the fundamental classes induced by that of $(X,\partial X)$. We denote these data by $(X;\partial_0X,\partial_1X)$; see \cite[\S2.3]{nonsimplysurgery}. All boundary inclusions are cofibrations.

\subsection{Embedded thickenings in a disk}\label{subsec:embeddedprelim}
Let $K$ be a connected finite CW complex of dimension at most $k$, with $k\leq n-3$, and fix a map $f:K\to D^n$. An embedded thickening of $f$ consists of a commutative homotopy pushout square
\[
 \begin{tikzcd}
 A\ar[r]\ar[d] & W\ar[d]\\
 K\ar[r,"f"'] & D^n
 \end{tikzcd}
\]
and a factorization $S^{n-1}=\partial D^n\to W\to D^n$ of the boundary inclusion. Let $P$ be the mapping cylinder of $A\to K$.
We also require that 
\begin{enumerate}[(i).]
\item  $A$ and $W$ are homotopy finite,
\item the map $A\to K$ is  $(n-k-1)$-connected,
\item $(P,A)$ and $(W,A\amalg S^{n-1})$ are Poincar\'e pairs of dimension $n$ whose fundamental classes are induced by $[D^n] \in H_n(D^n,S^{n-1};\mathbb Z)$.
\end{enumerate}
In particular $(P,A)$ is an $n$-thickening of $K$, and $W$ is its {\it complement} in $D^n$. This is \cite[def.~2.1]{relative} with ambient space $D^n$.
In the above definition, we need not assume that $A\amalg S^{n-1}\to W$ is a cofibration, since we may take a mapping cylinder.

To see that this definition agrees with the one in the introduction, replace $K$ in the square by the mapping cylinder $P$ (cf.~\cite[rem.~2.8]{euclidean}). We then have a codimension zero embedding of $(P,A)$ in $D^n$ together with the equivalence $K\xrightarrow{\simeq}P$. Conversely, given a thickening $h:K\xrightarrow{\simeq}P$ and a codimension zero embedding of $P$ with complement $W$, set $A=K\times_P^h\partial P$. As $A\to\partial P$ is an equivalence, the resulting square is a homotopy pushout. The two constructions are inverse up to weak equivalence.

The space $ET(K,D^n)$ is the classifying space of the category of these diagrams and their levelwise weak equivalences, fixing $K$, $D^n$, and $S^{n-1}$. We suppress the underlying map $f$ from the notation, since $\map(K,D^n)$ is contractible. This is the model of \cite[def.~2.1 and \S6]{peter}.

For a fixed Poincar\'e pair $(P,\partial P)$ of dimension $n$, the notation $E(P,D^n)$ denotes the space of codimension zero Poincar\'e embeddings, where $P$ and $\partial P$ are fixed \cite[\S3]{normalinvariants}. In $ET(K,D^n)$ the thickening and its boundary vary. Forgetting the complement defines a map
\[
 ET(K,D^n)\rightarrow T_n(K).
\]
Its homotopy fiber at a thickening $f:K\xrightarrow{\simeq}P$ is $E(P,D^n)$; see \S\ref{sec:embedded} and \cite[\S6]{peter}.

{\it Decompression} sends an embedding of $P$ in $D^n$ to an embedding of $P\times I$ in $D^{n+1}$ and defines
\[
 ET(K,D^n)\rightarrow ET(K,D^{n+1});
\]
see \cite[def.~2.3]{relative} and \cite[rem.~2.4]{peter}. The preferred stable framing of the disk restricts to one of $P$. This defines the lift $ET(K,D^n)\to T_n^{\mathrm{fr}}(K)$ of the introduction.

\section{The twisted dualizing spectrum}\label{sec:coefficient}
Recall that $R = \Sph [H]$. For a compact left $R$-module $M$, write
\[
 \D_RM=\Map_R(M,R).
\]
This is a right $R$-module.

Recall from \cite[\S1]{dualizing} that the {\it dualizing spectrum} is
\[
 D_H=\Map_R(\Sph,R)=\D_R\Sph.
\]
Since $BH\simeq K$ is finite of dimension $k$, the  $R$-module $\Sph \simeq \Sph \smsh (EH_+)$ has a finite free cell model up to weak equivalence with cells in degrees $0,\ldots,k$. Consequently, the dualizing spectrum $D_H$ has a finite free cell model with cells in degrees $-k,\ldots,0$.

Smashing with $L = S^{\xi_n}$ takes a free $R$-cell of dimension $j$ to a free $R$-cell of dimension $n+j$. It follows that the twisted dualizing spectrum $C=D_H\smsh L$ is a finite $R$-cell module of dimension at most $n$. Its underlying spectrum is $(n-k-1)$-connected.

\begin{lemma}\label{lem:algebra}
Let $E$ be a spectrum with $H$-action. Then there are natural equivalences of spectra
\begin{enumerate}[(i).]
 \item $\Map_H(C,E) \simeq (L^{-1}\smsh E)_{hH}$,
 \item $\Quad_H(C) \simeq (D_H\smsh D_H\smsh L)_{hH}
 \simeq (D_H\smsh L)^{hH}$,
 \item $\Map_H(C,(C\smsh C)_{hC_2}) \simeq\Quad_H(C)_{hC_2}$,
\end{enumerate}
where in (iii), we use \eqref{eq:C} to define the involution.
\end{lemma}
\begin{proof}
The  $R$-module $\Sph$ is compact, so taking its double dual yields $\Sph \simeq \D_R \D_R\Sph =  \D_RD_H $. 
By the finiteness of $D_H$ we infer
\[
 \Map_H(D_H,E)\simeq(\D_RD_H)\smsh_R E
 \simeq\Sph\smsh_R E\simeq E_{hH}.
\]
For (i), replace $E$ in the above display by $L^{-1}\smsh E$ and use adjunction.

For the first equivalence in (ii), take $E=C\smsh C$ in (i) and cancel one factor of $L$. The second is just the norm equivalence
\[
 (D_H\smsh E)_{hH}\simeq E^{hH}
\]
for $BH$ homotopy finite, applied to $E=D_H\smsh L$ (cf.~\cite[thm.~D]{dualizing}). Lastly, as $C$ is compact, $\Map_H(C,-)$ commutes with homotopy colimits. Taking $C_2$-homotopy orbits gives (iii).
\end{proof}

\section{The realization space and its quadratic invariant}\label{sec:realization}
In this section, let $C$ be an $r$-connected spectrum with $H$-action, where $r\geq1$. Assume $\dim_H C\leq d$. For the twisted dualizing spectrum $C$ of \S\ref{sec:coefficient}, we set
\[
 r:=n-k-1,\qquad d:=n.
\]
\begin{definition}
A {\it realization} of $C$ is a pair $(Y,e)$ in which $Y$ is a 1-connected based space with $H$-action and
\[
 e:\Sigma^\infty Y\xrightarrow{\simeq}C
\]
is an equivariant weak equivalence. 
\end{definition}

Let $\Top_{H,1}$ denote the category of 1-connected based spaces with $H$-action and $\Sp_H$ the category of spectra with $H$-action. Write $w$ for the subcategory of weak equivalences. The {\it moduli space of suspension structures} on $C$, denoted
\[
\Real_H(C),
\] 
is the classifying space of the left fiber $(\Sigma^\infty\downarrow C)$ at $C$ of the functor
\[
 \Sigma^\infty:w\!\Top_{H,1}\rightarrow w\Sp_H.
\]
Its objects are the realizations $(Y,e)$, and a morphism $(Y,e)\to(Y',e')$ is a based equivariant map $f:Y\to Y'$ satisfying
\[
 e'\circ\Sigma^\infty f=e.
\]
Such a map $f$ is automatically a weak equivalence, since $Y$ and $Y'$ are 1-connected. 
This is the equivariant version of the definition in \cite[\S1]{moduli}.

The Goodwillie tower of the functor $\Sigma^\infty\Omega^\infty$ yields a natural fiber sequence
\begin{equation}\label{eq:S2}
 D_2C\rightarrow S_2C\rightarrow C,
 \qquad D_2C=(C\smsh C)_{hC_2}, 
\end{equation}
where $S_2$ is the $2$-excisive approximation to $\Sigma^\infty\Omega^\infty$ and $D_2$ is its second homogeneous layer.
Apply these functors objectwise to spectra with $H$-action.

We now define the weak map $\kappa$ from $\Real_H(C)$ to $\Sec_H(S_2C\to C)$. Write $p:S_2C\to C$ and let $\mathcal S_H(p)$ be the category whose objects are maps $u:X\to S_2C$ of spectra with $H$-action such that $pu$ is a weak equivalence. A morphism $(X,u)\to(X',u')$ is a map $v:X\to X'$ satisfying $u'v=u$. Observe that $v$ is automatically a weak equivalence. With the usual model replacements, we have $B\mathcal S_H(p)\simeq\Sec_H(p)$ by the argument of \cite[ex.~2.2 and props.~2.18-2.19]{goodwillieklein}, where the right side is the section space of Definition \ref{def:sectionspace}.

The adjunction defines a functor from the realization category to $\mathcal S_H(p)$ by
\[
 (Y,e)\longmapsto
 \bigl(\Sigma^\infty Y
 \xrightarrow{\Sigma^\infty\bar e}\Sigma^\infty\Omega^\infty C
\to S_2C\bigr),
\]
where $\bar e$ is adjoint to $e$. On classifying spaces this defines the weak map
\begin{equation}\label{eq:kappa}
 \kappa:\Real_H(C)\to B\mathcal S_H(p)
 \simeq\Sec_H(p).
\end{equation}
Compare \cite[\S4, step~1]{moduli}.

The connecting map of \eqref{eq:S2} is
\begin{equation}\label{eq:quadraticconnecting}
 \delta_C:C\rightarrow\Sigma D_2C.
\end{equation}
Its equivariant homotopy class is the quadratic suspension spectrum obstruction of \cite[def.~3.1]{moduli}, applied objectwise to spectra with $H$-action. It lies in $[C,\Sigma D_2C]_H$, the group of homotopy classes of maps of spectra with $H$-action. No realization is required to define it.

Recall from \eqref{eq:normsequence} that $\delta_C=\partial\delta_C^\flat$ factors through the Tate spectrum, with all maps $H$-equivariant; see \cite[cor.~10.3]{moduli}.

\begin{lemma}\label{lem:quadraticobstruction}
There is a natural equivalence
\begin{equation}\label{eq:nullhomotopies}
 \Sec_H(S_2C\to C)
 \simeq\operatorname{Null}_H(\delta_C),
\end{equation}
where the right side is the space of paths from $\delta_C$ to the basepoint in $\Omega^\infty\Map_H(C,\Sigma D_2C)$. In particular, the section space is non-empty if and only if $[\delta_C]=0$ in $[C,\Sigma D_2C]_H$.
\end{lemma}
\begin{proof}
By \eqref{eq:S2}, $S_2C$ is the homotopy fiber of $\delta_C$. A section amounts to a lift of $\operatorname{id}_C$ to this homotopy fiber, i.e., an equivariant null-homotopy of $\delta_C$.
\end{proof}

Suppose now that $C$ admits a realization. Using the corresponding null-homotopy as basepoint, we identify the space of null-homotopies with
\[
 \Omega\bigl(\Omega^\infty\Map_H(C,\Sigma D_2C)\bigr)
 \simeq\Omega^\infty\Map_H(C,D_2C).
\]
Compare \cite[lem.~6.1 and \S4, step~1]{moduli}. 

For the twisted dualizing spectrum $C=D_H\smsh S^{\xi_n}$, Lemma \ref{lem:algebra} gives
\begin{equation}\label{eq:obstructiongroup}
 [C,\Sigma D_2C]_H
 \cong\pi_{-1}\bigl(\Quad_H(C)_{hC_2}\bigr).
\end{equation}
\begin{definition}\label{def:obstruction}
Let 
\[
o_n(\xi) \in \pi_{-1}\bigl(\Quad_H(C)_{hC_2}\bigr)
\]
 be the image of $[\delta_C]$ under the isomorphism \eqref{eq:obstructiongroup}.
\end{definition}

The obstruction $o_n(\xi)$ depends only on $\xi\: K \to BG$.
 
\subsection{A calculation on loop spaces}
We first compute the map on loop spaces needed for Theorem \ref{thm:realization}.

Fix $(Y,e)\in\Real_H(C)$. Let $P_j$ denote the $j$-excisive approximation to the identity functor $\mathrm{Id}$ on based spaces \cite[thm.~1.8 and \S8]{goodwillie}. Then we have the tower
\[
 \cdots\rightarrow P_jY\rightarrow P_{j-1}Y
 \rightarrow\cdots\rightarrow P_1Y\simeq QY,
\]
equipped with compatible maps $Y\to P_jY$, where $QY=\Omega^\infty\Sigma^\infty Y$. Put
\[
 U_j(Y)=\hofib_{u_Y}\bigl(\map_H(Y,P_jY)\rightarrow\map_H(Y,QY)\bigr).
\]
The fiber is taken at the stabilization $u_Y$. The maps $Y\to P_jY$ define compatible basepoints.

\begin{proposition}\label{prop:looptower}
There is an equivalence
\[
 \Omega_{(Y,e)}\Real_H(C)\simeq\holim_j U_j(Y),
\]
and the map
\begin{equation}\label{eq:loopconnect}
 \Omega_{(Y,e)}\Real_H(C)\rightarrow U_2(Y)
\end{equation}
is $(3r+1-d)$-connected. Moreover,
$
 U_2(Y)\simeq\Omega^\infty\Map_H(C,\Sigma^{-1}D_2C)
$.
\end{proposition}
\begin{proof}
This is the argument of \cite[cor.~5.2 and \S6]{moduli} applied to spaces and spectra with $H$-action. In fact, using derived $H$-mapping spaces and the inequality $\dim_H C\leq d$, we infer from the layer calculation that $U_j(Y)\to U_{j-1}(Y)$ is $(jr+1-d)$-connected for $j\geq2$. The estimate for \eqref{eq:loopconnect} follows on taking $j\geq3$. The identification of $U_2(Y)$ is just the calculation of the quadratic layer.
\end{proof}

\begin{remark}\label{rem:heuts}
Heuts's theory of Tate coalgebras provides a delooping of the tower $U_j(Y)$, with limit $\Real_H(C)$ and quadratic stage $\Sec_H(S_2C\to C)$; see \cite[thm.~0.3, ex.~3.1 and \S6.4]{heuts}. The construction applies objectwise to spaces and spectra with $H$-action.
\end{remark}

\subsection{Equivariant truncation}
Let $\pi=\pi_0H$, and let $R\to A=H\mathbb Z[\pi]$ be the canonical map from $R$ to its zeroth Postnikov section. On bounded below modules, the functor $A\smsh_R-$ preserves connectivity and detects equivalences. To see the second assertion, suppose that $M$ is nonzero and that its first nonzero homotopy group occurs in degree $j$. Then
\[
 \pi_j(A\smsh_RM)=\pi_jM.
\]
This follows by applying the connective truncation of $M$ at its lowest nonzero degree. In particular $A\smsh_RM$ is not homotopically trivial.

The following is a version of \cite[lem.~2.1]{moduli} for spectra with $H$-action. Its proof applies the truncation lemma \cite[lem.~4.1]{embedding} to retractive spaces over $BH$.

\begin{lemma}\label{lem:Htruncation}
Let $Y$ be a 1-connected based space with $H$-action and let $f:\Sigma^\infty Y\to C$ be a $d$-connected map of spectra with $H$-action, where $d\geq3$ and $\dim_H C\leq d$. There is an $H$-equivariant map $Z\to Y$, with $Z$ 1-connected, such that the composite
\[
 \Sigma^\infty Z\rightarrow\Sigma^\infty Y\xrightarrow{f}C
\]
is an equivalence.
\end{lemma}

\begin{proof}
Form the retractive space $P=EH\times_HY$ over $K$. Since $Y$ is 1-connected, $\pi_1P=\pi_1K=\pi$. With respect to the 
correspondence between $A$-modules and chain complexes of $\mathbb Z[\pi]$-modules, 
the module $A\smsh_R\Sigma^\infty Y$ corresponds to the chain complex $C_*(P,K;\mathbb Z[\pi])$. Choose a bounded below projective chain complex $D_*$ corresponding to $A\smsh_R C$. The condition $\dim_H C\leq d$ implies that $D_*$ has cohomological dimension at most $d$. Therefore, $f$ induces a $d$-connected chain map
\[
 C_*(P,K;\mathbb Z[\pi])\rightarrow D_*\, .
\]
By the truncation lemma \cite[lem.~4.1]{embedding}, there is a factorization $K\to P'\to P$ in which $(P',K)$ has relative dimension at most $d$ and $P'\to P$ is $(d-1)$-connected. Moreover, the composite
\[
 C_*(P',K;\mathbb Z[\pi])\rightarrow C_*(P,K;\mathbb Z[\pi])
 \rightarrow D_*
\]
is a chain equivalence.

Regard $P'$ as a retractive space by means of the composite $P'\to P\to K$ and the given section. Applying the construction of \S\ref{sec:spacesover} to $P'\to P$, we obtain a map $Z\to Y$ of based spaces with $H$-action. Observe that $Z$ is 1-connected, since $P'\to P$ is $2$-connected and both projections to $K$ admit sections. As $\Sigma^\infty Z\to C$ becomes an equivalence upon applying $A\smsh_R-$, it is itself an equivalence by the above change of rings argument.
\end{proof}

The following is a straightforward extension of Lemma \ref{lem:Htruncation}; its proof is left to the reader.

\begin{addendum} \label{add:Htruncation}The construction of Lemma \ref{lem:Htruncation} works relatively:
Suppose one is given a cofibration $C_0\to C$, a prescribed realization $\Sigma^\infty Z_0\simeq C_0$, and a map $Z_0\to Y$ compatible with $C_0\to C$. 
Assume that $\dim_H(C,C_0)\leq d$. Then there is a pair $(Z,Z_0)$ and  an $H$-equivariant map $Z \to Y$ such that
the composition
$\Sigma^\infty Z \to \Sigma^\infty Y \to  C$
is an equivalence that extends the given equivalence $\Sigma^\infty Z_0@> \simeq >> C_0$.
\end{addendum}

\subsection{Existence and classification of realizations}
We now show that the quadratic obstruction is the only obstruction in the metastable range and estimate the connectivity of $\kappa$.

\begin{theorem}\label{thm:realization}
Suppose $d\geq3$ and $3r+2-d\geq0$. Then the map $\kappa$ of \eqref{eq:kappa} is $(3r+2-d)$-connected, and $\Real_H(C)$ is non-empty if and only if $[\delta_C]=0$.
\end{theorem}
\begin{proof}
If the section space is empty, so is $\Real_H(C)$ by \eqref{eq:kappa}. Otherwise, we may choose a realization in Step one by appealing to the construction of Step two below.

\textit{Step one: The map on loop spaces.} Assuming $\Real_H(C)$ is non-empty, 
we will identify the map \eqref{eq:loopconnect} with $\Omega\kappa$. 
The assertion in positive degrees will then follow from Proposition \ref{prop:looptower}.

Fix a realization $(Y,e)$. Replacing $C$ by $\Sigma^\infty Y$ using $e$, we may assume that $C=\Sigma^\infty Y$ and $e=\operatorname{id}_C$. The section $s_Y$ splits $S_2C\to C$. With respect to this splitting the quadratic component of the evident map $QY\to\Omega^\infty S_2C$ is the stable Hopf invariant
\[
 h:QY\rightarrow\Omega^\infty D_2C;
\]
see \cite[\S1 and thm.~B]{stablehopf}. Write
\[
 \nu:Y\times I\rightarrow\Omega^\infty D_2C,
 \qquad \nu_0=hu_Y,\quad \nu_1=\ast,
\]
for its preferred null-homotopy on $Y \subset QY$. With respect to the identification
$P_2Y\simeq\hofib(h)$, the map $j_2:Y\to P_2Y$ is given by $(u_Y,\nu)$; see \cite[p.~653]{goodwillie}.

Recall that
\[
 U_2(Y)=\hofib_{u_Y}\bigl(\map_H(Y,P_2Y)\rightarrow\map_H(Y,QY)\bigr),
\]
with basepoint $j_2$. The null-homotopy $\nu$, the splitting determined by $s_Y$, and adjunction give equivalences
\begin{equation}\label{eq:loopspaceidentifications}
 U_2(Y)\simeq\Omega\map_H(Y,\Omega^\infty D_2C)
 \simeq\Omega_{s_Y}\Sec_H(S_2C\to C).
\end{equation}
A loop in $\mathcal M_H(C)$ based at $(Y,e)$ is represented by a based equivariant self-equivalence $f\:Y\to Y$ and a homotopy 
\[
 \gamma:C\smsh I_+\rightarrow C,
 \qquad \gamma_0=\Sigma^\infty f,\quad \gamma_1=\operatorname{id}_C.
\]
Its adjoint is the homotopy
\[
 \alpha:Y\times I\rightarrow QY,
 \qquad \alpha_0=u_Yf,\quad \alpha_1=u_Y.
\] With respect to the identifications in \eqref{eq:loopspaceidentifications}, both \eqref{eq:loopconnect} and $\Omega\kappa$ send $(f,\gamma)$ to the loop
\[
 \overline{\nu f}\ast(h\alpha)\ast\nu
\in \Omega\map_H(Y,\Omega^\infty D_2C).
\]
Here, the bar denotes path reversal and concatenation is read from left to right. It is readily verified from the definition of $\kappa$ and naturality of the unit that the two maps agree.

\textit{Step two: The map on components.} Let $s:C\to S_2C$ be a section. The map $\Sigma^\infty\Omega^\infty C\to S_2C$ is $(3r+3)$-connected. Since $\dim_H C\leq3r+2$, the section $s$ lifts to a section $\sigma:C\to\Sigma^\infty\Omega^\infty C$ of the counit. Form the homotopy pullback of
\[
 \Omega^\infty C\xrightarrow{\Omega^\infty\sigma}
 \Omega^\infty\Sigma^\infty\Omega^\infty C
 \xleftarrow{u_{\Omega^\infty C}}\Omega^\infty C.
\]
Denote the homotopy pullback by $V$ and observe that it is 1-connected. By \cite[lem.~3.4]{moduli} there is a $(3r+2)$-connected map $\Sigma^\infty V\to C$ which is $H$-equivariant by naturality. Applying Lemma \ref{lem:Htruncation}, we obtain a realization of $C$ whose associated section is $s$ up to homotopy. This proves surjectivity on path components.

To prove injectivity on components, we use the relative construction of \cite[thm.~4.1]{moduli} and Addendum \ref{add:Htruncation}. Lift the given section relative to the prescribed suspension spectrum and use the preferred unit homotopy to map the prescribed space into $V$. All the unit--counit homotopies remain relative to the prescribed space. Apply this construction to
\[
 \bigl(C\smsh I_+,\ C\wedge C\bigr),
\]
with the given realizations at the two ends and a path joining their quadratic sections. If $d+1\leq3r+2$, the construction applies and the two end inclusions are stable equivalences. As the spaces in question are 1-connected, the inclusions are weak equivalences. This proves injectivity on path components when $d\leq3r+1$.

Write $c=3r+2-d$. For $c=0$ surjectivity on components suffices. For $c\geq1$ the component map is a bijection, and the map on each loop space is $(c-1)$-connected by Proposition \ref{prop:looptower}. The existence assertion follows from Lemma \ref{lem:quadraticobstruction} and surjectivity on components.
\end{proof}

\begin{remark}
For thickenings we have
\[
 r=n-k-1,\qquad d=n,\qquad 3r+2-d=2n-3k-1.
\]
\end{remark}

\section{Poincar\'e recognition}\label{sec:recognition}
In this section we identify the realizations of the twisted dualizing spectrum $C$ with the sectioned Poincar\'e thickenings of $K$. 

We first describe an alternative model for $T_n(K)$. Let 
\[
\mathcal B_n(K) \subset w\cal U(K)
\] be the full subcategory whose objects are maps $a:A\to K$ whose mapping cylinder pairs are Poincar\'e $n$-thickenings.
The mapping cylinder, with its canonical equivalence from $K$, defines a functor $m_n:\mathcal B_n(K)\to\mathcal T_n(K)$.
Let $B_n(K) = B\mathcal B_n(K)$ be the classifying space of $\mathcal B_n(K)$.

\begin{lemma}  The functor $m_n$ induces a weak equivalence on classifying spaces:
\begin{equation}\label{eq:boundarymodel}
B_n(K)\xrightarrow[\simeq]{B m_n}T_n(K).
\end{equation}
\end{lemma}

\begin{proof} A functor $\mathcal T_n(K) \to \mathcal B_n(K)$ is defined by the homotopy fiber product
\[
 b_n(P,\partial P,f)=\bigl(K\times_P^h\partial P\rightarrow K\bigr).
\]
We leave it to the reader to verify that this functor defines a homotopy inverse to $m_n$.
\end{proof}

\subsection{A model for the normal invariant}
Let $a:A\to K$ be a map, and write $\tilde A$ for its thick homotopy fiber.  Set
\[
 T(a)=\cofib\bigl(\Sigma^\infty \tilde A_+\to\Sph\bigr)
       \simeq\Sigma^\infty\Su \tilde A.
\]
Here the map defining the cofiber is the augmentation. Observe that $T(a)$ is a compact $R$-module whenever $A$ and $K$ are homotopy finite. In fact, by pulling the principal $H$-bundle back to a finite model of $A$, we see that $\Sigma^\infty\tilde A_+$ has a finite $R$-cell model. The same is true of $\Sph$ by the finiteness of $K$.
Define the \emph{normal spectrum} of $a$ by
\begin{equation}\label{eq:normalmodel}
 \Norm(a)=\D_R T(a).
\end{equation}
The operation $a\mapsto \Norm (a)$ defines a contravariant homotopy functor.
Using \eqref{eq:oppositeclassifying}, we obtain a map 
of classifying spaces $\Norm:Bw\mathcal U(K)\to Bw\Sp_H$.

\begin{lemma}\label{lem:normalrecognition}
Suppose $A$ is homotopy finite and $a:A\to K$ is $2$-connected. Then the mapping cylinder pair of $a$ 
is a Poincar\'e pair of dimension $m$ if and only if the underlying spectrum of $\Norm(a)$ is weakly equivalent to $\Sigma^{-m}\Sph$. In that case, the unreduced Borel construction of the spectrum in \eqref{eq:normalmodel} represents the stable Spivak normal fibration of the mapping cylinder pair.
\end{lemma}
\begin{proof}
Put $N=\Norm(a)$. If $N$ is spherical, then by duality for compact $R$-modules we have
\[
 N\smsh T(a)\simeq D_H.
\]
The associated equivariant duality class
\[
 \Sph\longrightarrow (N\smsh T(a))_{hH}
\]
determines a relative fundamental class by the Thom isomorphism. By the argument of \cite[proof of thm.~A, p.~441]{dualizing}, the duality isomorphisms are induced by taking cap product with this class. As $a$ is $2$-connected, the same argument establishes Poincar\'e duality on $A$. The converse and the identification of the Spivak normal fibration follow from \cite[prop.~10.5 and rem.~10.6]{dualizing}.
\end{proof}

\begin{remark}\label{rem:normalframes}
For spectra $E$ and $F$ with $H$-action, let $\Eq_H(E,F)\subset\Omega^\infty\Map_H(E,F)$ be the subspace of weak equivalences.

Assume $A$ is homotopy finite, and let $L$ be an invertible local system of dimension $m$. Duality gives a natural equivalence of spaces
\begin{equation}\label{eq:normalframes}
 \Eq_H\bigl(T(a),D_H\smsh L\bigr)
 \simeq \Eq_H\bigl(L^{-1},\Norm(a)\bigr).
\end{equation}
The map in \eqref{eq:normalframes} sends an equivalence $f:T(a)\xrightarrow{\simeq}D_H\smsh L$ to
\[
 L^{-1}\simeq\D_R(D_H\smsh L)
 \xrightarrow{\D_Rf}\Norm(a).
\]
It is a weak equivalence because $\D_R$ is a duality on compact $R$-modules.
\end{remark}

\subsection{Sectioned thickenings}
Let $\mathcal P^{s}_{n+1}(K;\Sigma L)$ denote the classifying space of the category of Poincar\'e $(n+1)$-thickenings $a:E\to K$ with a specified section and an equivalence
\[
 (\Sigma L)^{-1}\xrightarrow{\simeq}\Norm(a).
\]
Morphisms are weak equivalences over $K$ preserving the sections and compatible with the normal identifications.
The construction of \S\ref{sec:spacesover} identifies, up to homotopy, retractive spaces over $K$ with based spaces with $H$-action. If $Y$ is the associated based space with $H$-action, then there is an equivariant weak equivalence
\begin{equation}\label{eq:sectioncofiber}
 T(a)\simeq\Sigma\Sigma^\infty Y.
\end{equation}
This equivalence is natural in maps of retractive spaces; it is the cofiber of the augmentation of $Y_+$, split by the given basepoint.

For an object $a:A\to K$ of $\mathcal B_n(K)$, an identification of its stable tangent invariant with $\xi$ is an equivalence $L^{-1}\simeq\Norm(a)$. By \eqref{eq:normalframes} it determines $T(a)\simeq C$.

\begin{definition}\label{def:boundarysuspension}
The \emph{boundary-suspension map}
\begin{equation}\label{eq:boundarysuspension}
 \rho:T_n(K;\xi)\rightarrow\Real_H(C)
\end{equation}
is defined using  \eqref{eq:boundarymodel} by
\[
 \rho(a)=\bigl(\Su \tilde A,\ T(a)\xrightarrow{\simeq}C\bigr),
\]
where $\tilde A$ is the thick homotopy fiber of $a:A\to K$ and the equivalence $T(a)\simeq C$ is induced by the specified tangent identification.
\end{definition}

\begin{proposition}\label{prop:recognition}
There is a weak equivalence of spaces
\[
 \Real_H(C)\simeq\mathcal P^{s}_{n+1}(K;\Sigma L).
\]
\end{proposition}
\begin{proof}
The maps are given by
\[
 \begin{aligned}
 (Y,e)&\mapsto\bigl(EH\times_HY\to K,\ s,\ \nu_e\bigr),\\
 (a:E\to K,s,\nu)&\mapsto
 \bigl((EH\times_K E)/EH,\ e_\nu\bigr).
 \end{aligned}
\]
The section $s$ in the first map is induced by the basepoint of $Y$. The pullback and quotient in the second map use the given section as in \S\ref{sec:spacesover}. The identifications $\nu_e$ and $e_\nu$ correspond under the natural equivalence
\begin{equation}\label{eq:sectionframes}
 \Eq_H(\Sigma^\infty Y,C)
 \simeq\Eq_H\bigl((\Sigma L)^{-1},
              \D_R(\Sigma\Sigma^\infty Y)\bigr),
\end{equation}
obtained from \eqref{eq:normalframes} and \eqref{eq:sectioncofiber}.

Homotopy finiteness follows from Lemma \ref{lem:Hfiniteness} and Poincar\'e duality from Lemma \ref{lem:normalrecognition}. We leave it to the reader to verify that the maps are mutually inverse up to homotopy.
\end{proof}

\subsection{Relative families}\label{subsec:relativefamilies}
For a pair $(B,B_0)$, by a \emph{relative homotopy problem} in $T_m(K)$ we mean a map $B\to T_m(K)$ with prescribed restriction to $B_0$. Homotopies are taken relative to $B_0$. The following comparison allows us to apply the relative embedding theorem to such problems. We omit the proof.

\begin{lemma}\label{lem:relativefamilies}
Assume $k\leq m-3$ and let $(B,B_0)$ be a finite simplicial pair. After subdividing $B$ relative to $B_0$, we may represent a relative homotopy problem in $T_m(K)$ by a cofibrant diagram of Poincar\'e triads
\[
 (M_\sigma;\partial_0M_\sigma,\partial_1M_\sigma),
 \qquad \partial_1M_\sigma=\bigcup_{\varnothing\ne\tau\subsetneq\sigma}M_\tau,
\]
of dimension $m+\dim\sigma$, with compatible equivalences $K\times\sigma\xrightarrow{\simeq}M_\sigma$. 

Furthermore, we require
\begin{enumerate}[(i).]
\item $M_\sigma\cap M_\tau=M_{\sigma\cap\tau}$, with $M_\varnothing=\varnothing$, 
\item $\partial_0M_\sigma\cap M_\tau=\partial_0M_\tau$ for $\varnothing\ne\tau\subseteq\sigma$, and
\item the map $\partial_0M_\sigma\to M_\sigma$ is $(m-k-1)$-connected.
\end{enumerate}
The data on $B_0$ are held fixed. We require that the fundamental classes be compatible with respect to the boundary maps.
\end{lemma}

\begin{addendum} 
The above comparison also holds for sectioned thickenings, with compatible lifts $K\times\sigma\to \partial_0M_\sigma$ of the structural equivalences, and with specified stable normal identifications. 
\end{addendum}

\section{The geometric compression calculation}\label{sec:compression}
We will prove that the boundary-suspension map \eqref{eq:boundarysuspension} is $(2n-3k-3)$-connected. The following is a Poincar\'e version of the compression argument in Aouina--Klein \cite[\S1]{aouinaklein}.

\begin{lemma}\label{lem:complement}
Let $(W,\partial W)$ be a Poincar\'e pair of dimension $n+1$, and suppose $W\simeq K$. Assume $\partial W\to W$ induces an isomorphism on fundamental groups. Suppose a section $s:K\to \partial W$ of $\partial W\to W\simeq K$ underlies a Poincar\'e embedding
\[
 \partial W\simeq M\cup_A N,
\]
where $M\simeq K$ and $A\to M$ is at least $2$-connected. Then $N\to W$ is a homotopy equivalence. Moreover, the composite $A\to M\simeq K$ defines a Poincar\'e $n$-thickening of $K$, and there is an equivalence
\[
 \partial W\simeq S_K A
\]
over $K$, carrying $s$ to the left inclusion $K\to S_K A$.
\end{lemma}
\begin{proof}
As $M\to W$ represents the section, it is a homotopy equivalence. In particular, $H^*(W,M)=0$ for any system of local coefficients. By Poincar\'e duality for the triad $(W;M,N)$ we have $H_*(W,N)=0$ as well.

On the other hand, $\pi_1A\to\pi_1M$ is an isomorphism. Applying the van Kampen theorem to $\partial W\simeq M\cup_A N$, we see that $\pi_1N\to\pi_1(\partial W)$ is an isomorphism. The same is therefore true of $\pi_1N\to\pi_1W$. By the Whitehead theorem with local coefficients, $N\to W$ is a homotopy equivalence.

By definition of a Poincar\'e embedding, $(M,A)$ is a Poincar\'e pair of dimension $n$. As $M\simeq K$ has homotopy dimension at most $k$, it follows from Poincar\'e duality and the relative Hurewicz theorem that $A\to M$ is $(n-k-1)$-connected. This shows that $A\to M\simeq K$ defines an $n$-thickening.

The equivalences $M\to W\simeq K$ and $N\to W\simeq K$ induce
\[
 \partial W\simeq\hocolim(M\leftarrow A\to N)
 \simeq\hocolim(K\leftarrow A\to K)=S_K A.
\]
The comparison is over $K$ and carries $s$ to the left inclusion.
\end{proof}

\begin{addendum}\label{add:complement}
Assume the hypotheses of Lemma \ref{lem:complement} in the relative setting of a Poincar\'e triad $(W;\partial_0 W,\partial_1 W)$, with the section embedded in $\partial_0 W$. Suppose the embedding agrees on $\partial_1 W$ with a prescribed lower-dimensional thickening and suspension identification. Then $A\to K$ extends the prescribed thickening, and $\partial_0 W\simeq S_K A$ over $K$ rel $\partial_0 W\cap \partial_1 W$, using the prescribed fiberwise suspension identification there.
\end{addendum}
The proof of the addendum is left to the reader.

Recall the boundary-suspension map of Definition \ref{def:boundarysuspension},
\[
 \rho:T_n(K;\xi)\rightarrow\Real_H(C).
\]

\begin{proposition}\label{prop:rhoPD}
The boundary-suspension map $\rho$ is $(2n-3k-3)$-connected.
\end{proposition}
\begin{proof}
We may assume $2n-3k-3\geq0$.

\textit{Existence.} Let $(Y,e)\in\Real_H(C)$. By Proposition \ref{prop:recognition}, it determines a Poincar\'e pair $(W,\partial W)$ of dimension $n+1$, with $W\simeq K$, a section $s:K\to\partial W$, and a stable normal identification $\nu_W\simeq(\Sigma L)^{-1}$. As $s$ is $(n-k-1)$-connected, we infer from \cite[thm.~A]{relative} that it is represented by a Poincar\'e embedding
\[
 \partial W\simeq M\cup_A N,
\]
where $M\simeq K$ and $A\to M$ is $(n-k-1)$-connected. By Lemma \ref{lem:complement}, $a:A\to M\simeq K$ is an $n$-thickening and $\partial W\simeq S_K A$ over $K$, with $s$ corresponding to the left inclusion.

Passing to thick fibers, we obtain a based $H$-equivalence $\Su\tilde A\simeq Y$. On taking suspension spectra and composing with $e$ we have $T(a)\simeq C$, which by \eqref{eq:normalframes} amounts to a normal identification of $a$. With this choice $\rho(a)$ and $(Y,e)$ lie in the same path component of $\Real_H(C)$. This proves surjectivity on path components.

\textit{The relative case.} Let $1\leq j\leq2n-3k-3$ and consider a lifting problem over $(D^j,S^{j-1})$. By Proposition \ref{prop:recognition} and Lemma \ref{lem:relativefamilies}, after triangulation and homotopy relative to the boundary, the lifting problem is represented by sectioned Poincar\'e triads $(W_\sigma;\partial_0W_\sigma,\partial_1W_\sigma)$ of dimension $n+\dim\sigma+1$. The family carries normal identifications and agrees with the prescribed suspension on the parameter boundary.

We apply the relative embedding theorem successively over the simplices while fixing the embeddings already constructed on their faces. On an $i$-simplex, with $i\leq j$, the section has relative dimension at most $k+i$, target dimension $n+i$, and connectivity $n-k-1$. The theorem \cite[thm.~A]{relative} applies since
\[
 n-k-1\geq2(k+i)-(n+i)+2
 \quad\Longleftrightarrow\quad
 i\leq2n-3k-3.
\]
By construction the neighborhoods and complements agree on common faces. We may therefore compress relative to these faces by Addendum \ref{add:complement}. As in the absolute case, the equivalence $T(a)\simeq C$ specifies the normal identification by \eqref{eq:normalframes}. By naturality it agrees on $S^{j-1}$ with the one we started with. Passing back to the categorical model as in Lemma \ref{lem:relativefamilies}, we obtain the desired lift relative to $S^{j-1}$.
\end{proof}

\section{The fiber of the stabilization map}\label{sec:conclusion}
\begin{proof}[Proof of Theorem \ref{thm:main}]
Consider the composition
\begin{equation}\label{eq:unbasedcomparison}
 T_n(K;\xi)\xrightarrow{\rho}\Real_H(C)
 \xrightarrow{\kappa}\Sec_H(S_2C\rightarrow C)
 \simeq\operatorname{Null}_H(\delta_C),
\end{equation}
where the last equivalence is that of Lemma \ref{lem:quadraticobstruction}.
By Proposition \ref{prop:rhoPD}, $\rho$ is $(2n-3k-3)$-connected, whereas $\kappa$ is $(2n-3k-1)$-connected by Theorem \ref{thm:realization} with $r=n-k-1$ and $d=n$. It follows that \eqref{eq:unbasedcomparison} is $(2n-3k-3)$-connected. Since $2n-3k-3\geq0$, the source is non-empty if and only if $\delta_C$ is equivariantly null-homotopic, i.e., if and only if $o_n(\xi)=0$ by \eqref{eq:obstructiongroup}.

Now choose a basepoint $\beta\in T_n(K;\xi)$. Using its image under \eqref{eq:unbasedcomparison} as basepoint, we identify the space of null-homotopies of $\delta_C$ with
\[
 \Omega^\infty\Map_H(C,D_2C)
 \simeq\Omega^\infty\bigl(\Quad_H(C)_{hC_2}\bigr),
\]
where the equivalence is that of Lemma \ref{lem:algebra}. Under this identification $\beta$ maps to zero. This proves \eqref{eq:target}.
\end{proof}

On path components, the following corollary recovers \cite[lem.~12.2]{surgery}.

\begin{corollary}\label{cor:stable}
The stable tangent map defines an equivalence
\[
 T_\infty(K)\simeq\map(K,BG).
\]
In particular, $T_n(K;\xi)$ is the homotopy fiber of stabilization.
\end{corollary}
\begin{proof}
By Lemma \ref{lem:algebra}(ii), $\Quad_H(C)\simeq C^{hH}$. Mapping out of the trivial $R$-module lowers connectivity by at most $k$, so this spectrum is $(n-2k-1)$-connected. Taking $C_2$-homotopy orbits preserves this bound. Consequently, 
\[
 \pi_{-1}\bigl(\Quad_H(C)_{hC_2}\bigr)=0
 \qquad\text{if }n\geq2k.
\]
The existence assertion of Theorem \ref{thm:main} now shows that every stable spherical tangent class is realized once $n$ is sufficiently large.

Since $2n-3k-3\geq n-2k$ for $n\geq k+3$, the comparison in Theorem \ref{thm:main} shows that the fiber of the tangent map is $(n-2k-1)$-connected, whenever the displayed bounds apply. These connectivities tend to infinity with $n$. Filtered homotopy colimits of spaces commute with finite homotopy limits, so the fiber of the stable tangent map at every class is contractible. This proves the assertion.
\end{proof}

\subsection{The closed Poincar\'e case}\label{subsec:closed}
Suppose $K$ is a Poincar\'e duality space of dimension $k$. If $K\simeq P$ is a Poincar\'e $n$-thickening, then the homotopy fiber of $\partial P\to P$ is $(n-k-1)$-spherical \cite[thm.~A, prop.~10.5 and rem.~10.6]{dualizing}. Conversely, the mapping cylinder of an $(n-k-1)$-spherical fibration over $K$ defines such a thickening. As the two constructions are homotopy inverse to one another on moduli spaces, we have
\[
 T_n(K)\simeq\map(K,BG_{n-k}).
\]
Here $G_q$ is the topological monoid of unbased homotopy self-equivalences of $S^{q-1}$ with stabilization
$G_q \to G_{q+1}$ given by unreduced suspension.
If $\eta$ denotes the class of the boundary fibration, then the stable tangent class of the thickening is $\tau_K+\eta$. It follows that
\[
 T_n(K;\xi)\simeq
 \hofib_{\xi-\tau_K}\bigl(\map(K,BG_{n-k})\to\map(K,BG)\bigr).
\]
The corresponding assertion about concordance classes is recorded in \cite[rem.~12.6]{surgery}.

\section{Embedded thickenings}\label{sec:embedded}
Throughout this section, $n\geq6$, $k\leq n-3$, and
\[
 c=2n-3k-4\geq0.
\]

\subsection{Evaluation on the collapse}
We now construct the map of spectra $\lambda$ of Theorem \ref{thm:embedded}.
\medskip

\noindent {\it Construction.} Let $F:\Sp\to\Sp$ be a continuous homotopy functor and let $C$ be a spectrum with $H$-action. The image of the $H$-invariant weak map $C\to C_{hH}$ under $F$ is the diagram of $H$-equivariant maps
\[
 F(C)\xleftarrow{\simeq}F(C\smsh EH_+)\rightarrow F(C_{hH}),
\]
where $H$ acts trivially on the right. By adjunction we have a map
\begin{equation}\label{eq:functororbits}
 F(C)_{hH}\rightarrow F(C_{hH}).
\end{equation}
The construction is natural in $C$ and in continuous natural transformations of $F$.

We now specialize to the framed case, i.e., $L=S^n$ and $C=\Sigma^nD_H$ in the notation of \S\ref{sec:coefficient}. Consider the composite
\[
\Map_H(C,F(C)) @> \simeq >> S^{-n} \smsh F(C)_{hH} @>>> S^{-n} \smsh F(C_{hH})\, .
\]
The first map is the equivalence of Lemma \ref{lem:algebra}(i) and the second is induced by \eqref{eq:functororbits}. Applying the construction to $D_2(C) \to S_2(C) \to C$, we obtain a commutative diagram in which the rows are fiber sequences
\begin{equation}\label{eqn:natural-construction}
\begin{tikzcd}
\Map_H(C,D_2(C)) \ar[r]\ar[d,"\lambda"'] & \Map_H(C,S_2(C)) \ar[r]\ar[d,"\mu"] & \Map_H(C,C)\ar[d,"\simeq"] \\
\Sigma^{-n} D_2(C_{hH}) \ar[r] & \Sigma^{-n}  S_2(C_{hH}) \ar[r] &  \Sigma^{-n} C_{hH}.
\end{tikzcd}
\end{equation}
The right vertical map is an equivalence by Lemma \ref{lem:algebra}(i). It follows that the left square is homotopy cartesian.
The image of $\operatorname{id}_C$ under the right vertical equivalence defines a map
\begin{equation}\label{eq:canonicalcollapse}
 \alpha:\Sigma^n\Sph\rightarrow C_{hH}.
\end{equation}
For a framed thickening $P$, the equivalence $C_{hH}\simeq\Sigma^\infty(P/\partial P)$ of \eqref{eq:normalframes} identifies $\alpha$ with its stable collapse.
In what follows we write
\[
 \begin{aligned}
 A&=\Map_H(C,D_2C)\simeq\Quad_H(C)_{hC_2},\\
 B&=\Sigma^{-n}D_2(C_{hH}).
 \end{aligned}
\]
\begin{definition}
The map of spectra $\lambda:A\to B$ is the left vertical map of \eqref{eqn:natural-construction}.
\end{definition}

\begin{remark}
The map $\lambda$ also has the following description.
Write $H\wr C_2=(H\times H)\rtimes C_2$ for the wreath product, where $C_2$ interchanges the two copies of $H$. 
It acts on $C\smsh C$ in the evident way. By the identification of Lemma \ref{lem:algebra}(i), $\lambda$ corresponds to the map
\begin{equation}\label{eq:diagonalorbits}
 \Sigma^{-n}(C\smsh C)_{h(H\times C_2)}
 \rightarrow
 \Sigma^{-n}(C\smsh C)_{h(H\wr C_2)}
\end{equation}
induced by the homomorphism
\[
 H\times C_2\rightarrow H\wr C_2,
 \qquad (h,\epsilon)\mapsto((h,h),\epsilon).
\]
On the source, $H$ acts diagonally and $C_2$ interchanges the spectrum factors.
\end{remark}

\begin{proof}[Proof of Corollary \ref{cor:embeddedclosed} assuming Theorem \ref{thm:embedded}]
Take $BH\simeq M$ and $C=\Sigma^nD_H$. By \cite[cor.~5.1]{dualizing}, $D_H$ is the sphere spectrum with $H$-action associated to $\nu$. In particular, $(D_H)_{hH}\simeq M^\nu$ and $(D_H\smsh D_H)_{hH}\simeq M^{2\nu}$, where the latter equivalence is $C_2$-equivariant.

Observe that $S^n\smsh S^n$ with the interchange action is equivariantly homeomorphic to $S^n\smsh S^{n\sigma}$. With these identifications the map \eqref{eq:diagonalorbits} is just $(S^{n\sigma}\smsh\Delta_\nu)_{hC_2}$. Its homotopy cofiber is $W_n(M)$ by definition. We infer that $\hofib(\lambda)\simeq\Sigma^{-1}W_n(M)$ and $\pi_{-1}\hofib(\lambda)\cong\pi_0W_n(M)$. The result now follows from Theorem \ref{thm:embedded} and \S\ref{subsec:closed}, taking $K=M$ and $k=m$.
\end{proof}

\subsection{The existence obstruction}\label{subsec:embeddedobstruction}
Let $\mu$ be the middle vertical map of \eqref{eqn:natural-construction}, and put $V=\hofib(\lambda)$. The left square of \eqref{eqn:natural-construction} is homotopy cartesian, so there is a fiber sequence of spectra
\begin{equation}\label{eq:embeddingobstructionsequence}
 V\rightarrow\Map_H(C,S_2C)
 \xrightarrow{\mu}\Sigma^{-n}S_2(C_{hH}).
\end{equation}
Recall that $\Sigma^n\Sph=\Sigma^\infty S^n$. By \eqref{eq:kappa} we have a preferred section $\sigma_n$ of $S_2(\Sigma^n\Sph)\to\Sigma^n\Sph$ (cf.~\cite[\S4, step~1]{moduli}). Consider the lift
\begin{equation}\label{eq:preferredcollapselift}
 \tilde\alpha:\Sigma^n\Sph
 \xrightarrow{\sigma_n}S_2(\Sigma^n\Sph)
 \xrightarrow{S_2(\alpha)}S_2(C_{hH})
\end{equation}
of $\alpha$. Regard $\tilde\alpha$ as a point of $\Omega^\infty\Sigma^{-n}S_2(C_{hH})$. Define
\begin{equation}\label{eq:embeddedobstructiondefinition}
 e_n(K)=\partial[\tilde\alpha]\in\pi_{-1}V,
\end{equation}
where $\partial$ is the connecting homomorphism of \eqref{eq:embeddingobstructionsequence}. Observe that to define $e_n(K)$ we have used the canonical suspension spectrum structure on $\Sigma^n\Sph$ without having to choose a realization of $C$.

Set
\begin{equation}\label{eq:embeddedliftspace}
 \mathcal V_{\tilde\alpha}=\hofib_{\tilde\alpha}\bigl(
 \Omega^\infty\mu:\Omega^\infty\Map_H(C,S_2C)
 \rightarrow\Omega^\infty\Sigma^{-n}S_2(C_{hH})\bigr).
\end{equation}
The homotopy fiber sequence \eqref{eq:embeddingobstructionsequence} implies that $\mathcal V_{\tilde\alpha}$ is non-empty if and only if $e_n(K)=0$. A choice of point in $\mathcal V_{\tilde\alpha}$ identifies it up to homotopy with $\Omega^\infty V$.

Let $\mathcal L_\alpha$ be the space of lifts of $\alpha$ through $S_2(C_{hH})\to C_{hH}$, with basepoint $\tilde\alpha$. Taking homotopy fibers over $\operatorname{id}_C$ and $\alpha$ in \eqref{eqn:natural-construction} yields a map
\begin{equation}\label{eq:sectionrestriction}
 r:\Sec_H(S_2C\to C)\rightarrow\mathcal L_\alpha,
 \qquad s\mapsto\bar s\alpha,
\end{equation}
where $\bar s$ is obtained by taking homotopy orbits and applying \eqref{eq:functororbits}.

\begin{remark}
Choose a section $s_0$ and take $r(s_0)$ as basepoint of $\mathcal L_\alpha$. Translating by these basepoints, we obtain a homotopy commutative square
\[
 \begin{tikzcd}
 \Sec_H(S_2C\to C)\ar[r,"r"]\ar[d,"\simeq"'] &
 \mathcal L_\alpha\ar[d,"\simeq"]\\
 \Omega^\infty A\ar[r,"\Omega^\infty\lambda"'] & \Omega^\infty B.
 \end{tikzcd}
\]
\end{remark}

As the right vertical map of \eqref{eqn:natural-construction} is an equivalence, we have
\[
 \mathcal V_{\tilde\alpha}\simeq\hofib_{\tilde\alpha}(r).
\]
In particular, a point of $\mathcal V_{\tilde\alpha}$ consists of an equivariant section $s$ together with a path from $\bar s\alpha$ to $\tilde\alpha$ through lifts of $\alpha$.

\subsection{The Hopf invariant of the collapse}
Let $x$ be a framed thickening represented by $P'$ and set $s_x=\kappa\rho(x)$ (cf.~\eqref{eq:boundarysuspension} and \eqref{eq:kappa}). Write $\bar s_x:C_{hH}\to S_2(C_{hH})$ for the section obtained from $s_x$ by means of \eqref{eq:functororbits}. The framing identifies $\Sigma^\infty(P'/\partial P')$ with $C_{hH}$ and the stable collapse $\alpha_x$ with $\alpha$. With respect to this identification, $\bar s_x$ is just the section associated to $P'/\partial P'$, by naturality of \eqref{eq:kappa}.

Recalling the section $\sigma_n$ of \eqref{eq:preferredcollapselift}, consider the diagram of spectra
\[
 \begin{tikzcd}
 \Sigma^n\Sph\ar[r,"\sigma_n"]\ar[d,"\alpha"'] &
 S_2(\Sigma^n\Sph)\ar[d,"S_2(\alpha)"]\\
 C_{hH}\ar[r,"\bar s_x"'] & S_2(C_{hH}),
 \end{tikzcd}
\]
{\it which need not commute.} The composites of the two maps $\Sigma^n\Sph\to S_2(C_{hH})$ with $S_2(C_{hH})\to C_{hH}$ are homotopic to $\alpha$, by the section homotopies. The difference of the two lifts therefore defines a map $\Sigma^n\Sph\to D_2(C_{hH})$. More precisely, $\bar s_x$ defines a splitting
\[
 S_2(C_{hH})\simeq D_2(C_{hH})\vee C_{hH},
\]
and we project $S_2(\alpha)\sigma_n$ onto the first summand. This construction is natural in $x$ and defines a map
\begin{equation}\label{eq:collapsehopf}
 \chi:T_n^{\mathrm{fr}}(K)\rightarrow\Omega^\infty B.
\end{equation}
Under the identification $\Omega^nQD_2(P'/\partial P')\simeq\Omega^\infty B$, $\chi(x)$ is the stable Hopf invariant $(\Omega^nh)(\alpha_x)$, where
\[
 h:Q(P'/\partial P')\rightarrow QD_2(P'/\partial P').
\]
This follows from the description of $h$ in the proof of Theorem \ref{thm:realization} and naturality of \eqref{eq:kappa}; see \cite[\S1 and thm.~B]{stablehopf}.

\subsection{Proof of Theorem \ref{thm:embedded}}\label{subsec:embeddedproof}
\begin{proof}
We construct a map to $\mathcal V_{\tilde\alpha}$ (cf.~\eqref{eq:embeddedliftspace}) as the composite
\[
 ET(K,D^n)\xrightarrow{\eta}\hofib(\chi)
\to \mathcal V_{\tilde\alpha}.
\]
We will show that the first map is $c$-connected and the second is $(c+1)$-connected.

For an $n$-thickening $P$ of $K$, let 
\[
I(P,D^n) :=\hocolim_j E(P\times D^j,D^{n+j})
\] be its space of Poincar\'e immersions \cite[def.~1.20]{relativehopf}. Let $IT(K,D^n)$ be the moduli space of pairs $(K\simeq P,i)$ with $i\in I(P,D^n)$. As the classification of immersions by stable normal trivializations is natural with respect to equivalences of thickenings, there is a weak equivalence over $T_n(K)$
\begin{equation}\label{eq:immersedthickenings}
 IT(K,D^n)\simeq T_n^{\mathrm{fr}}(K);
\end{equation}
see \cite[lem.~3.3--3.4 and rem.~1.24]{normalinvariants}. The forgetful maps from $ET(K,D^n)$ and $IT(K,D^n)$ to $T_n(K)$ have homotopy fibers $E(P,D^n)$ and $I(P,D^n)$ at $P$, respectively.

For an embedded thickening the collapse is unstable. Naturality of the unit supplies a preferred null-homotopy of its stable Hopf invariant. This defines $\eta$ over $T_n^{\mathrm{fr}}(K)$.

To prove its connectivity, fix a framed thickening $x$ represented by $P$. Write $\Omega^n_\perp(P/\partial P)$ for the space of unstable normal invariants, i.e., based maps carrying the fundamental class of $S^n$ to a fundamental class of $(P,\partial P)$, and define $\Omega^n_\perp Q(P/\partial P)$ similarly. 
The collapse map produces a commutative square
\begin{equation}\label{eq:compressioncollapse}
 \begin{tikzcd}
 E(P,D^n)\ar[r]\ar[d] & \Omega^n_\perp(P/\partial P)\ar[d]\\
 I(P,D^n)\ar[r,"\simeq"'] & \Omega^n_\perp Q(P/\partial P).
 \end{tikzcd}
\end{equation}
The lower map is an equivalence by \cite[lem.~3.3 and prop.~1.14]{normalinvariants}. By \cite[thm.~B]{compression}, in the form of \cite[thm.~B and rem.~1.22(2)]{normalinvariants}, the square is $c$-cartesian.

Take vertical homotopy fibers in \eqref{eq:compressioncollapse} at the immersion corresponding to $x$ and at its stable collapse $\alpha_x$. Then the resulting map from $\hofib_x\bigl(ET(K,D^n)\to T_n^{\mathrm{fr}}(K)\bigr)$ to the homotopy fiber of stabilization at $\alpha_x$ is $c$-connected. As $P/\partial P$ is $(n-k-1)$-connected, the map from the latter fiber to the space of null-homotopies of $\chi(x)$ is $(c+2)$-connected by the EHP sequence \cite[p.~17]{stablehopf}. The composite is just the map induced by $\eta$ on homotopy fibers at $x$. We conclude that $\eta$ is $c$-connected.

To treat the second map, observe that by \eqref{eq:collapsehopf} the following square is homotopy cartesian.
\begin{equation}\label{eq:unbasedembeddedcomparison}
 \begin{tikzcd}[column sep=large]
 \hofib(\chi)\ar[r]\ar[d] & \mathcal V_{\tilde\alpha}\ar[d]\\
 T_n^{\mathrm{fr}}(K)\ar[r,"\kappa\rho"'] & \Sec_H(S_2C\to C).
 \end{tikzcd}
\end{equation}
By \eqref{eq:unbasedcomparison} the lower horizontal map is $(c+1)$-connected. The same is true of the upper horizontal map. It follows that the composite $ET(K,D^n)\to\mathcal V_{\tilde\alpha}$ is $c$-connected.

Recall from \eqref{eq:embeddedobstructiondefinition} and \eqref{eq:embeddingobstructionsequence} that $\mathcal V_{\tilde\alpha}$ is non-empty if and only if $e_n(K)=0$. As $c\geq0$, the same is true of $ET(K,D^n)$. A choice of embedded thickening gives a basepoint for $\mathcal V_{\tilde\alpha}$ and thereby a based equivalence $\mathcal V_{\tilde\alpha}\simeq\Omega^\infty V$. This completes the proof, since $V=\hofib(\lambda)$.
\end{proof}

\appendix

\section{Smooth thickenings}\label{sec:smooth}

Assume $n\geq6$ and $k\leq n-3$. We use the $\Delta$-set $T_n^\diff(K)_\bullet$ of \cite[def.~3.1]{aouina}. A $0$-simplex is a pair $(P,f)$, where $P$ is a compact smooth $n$-manifold with connected boundary and $f:K\to P$ is a simple homotopy equivalence. We require $\partial P\to P$ to induce an isomorphism on fundamental groups.

For $j\geq1$, a $j$-simplex is a diagram of smooth manifold triads $(P_\sigma;\partial_0P_\sigma,\partial_1P_\sigma)$ of dimension $n+\dim\sigma$, indexed by the non-empty faces of $\Delta^j$, with the face and compatibility conventions of Lemma \ref{lem:relativefamilies}. The boundary faces have compatible collars, and the structural maps $f_\sigma:K\times\sigma\to P_\sigma$ are simple homotopy equivalences. Here $\partial_0P_\sigma$ is the complementary boundary denoted $\partial_1P_\sigma$ in \cite[\S2]{aouina}. We require $\partial_0P_\sigma\to P_\sigma$ to induce isomorphisms on path components and fundamental groups, and each face inclusion $(P_\tau,\partial_0P_\tau)\to(P_\sigma,\partial_0P_\sigma)$ to be a simple homotopy equivalence of pairs. The face operators are restrictions. In particular, a $1$-simplex is an $s$-cobordism of pairs with compatible structural maps. Define
\[
 T_n^\diff(K)=\bigl|T_n^\diff(K)_\bullet\bigr|.
\]

We continue to use $T_n(K)$ for Poincar\'e thickenings. The stable tangent bundle defines a map $T_n^\diff(K)\to\map(K,BO)$. For $\xi:K\to BO$, set
\[
 T_n^\diff(K;\xi)=\hofib_\xi
 \bigl(T_n^\diff(K)\rightarrow\map(K,BO)\bigr).
\]
Let $J:BO\to BG$ classify the stable spherical fibration associated to the universal stable vector bundle. Put $L=S^{(J\xi)_n}$ and $C=D_H\smsh L$.

\subsection{The surgery comparison}

The following result compares smooth and Poincar\'e thickenings. We also write $J$ for the induced map $\map(K,BO)\to\map(K,BG)$.

\begin{proposition}\label{prop:smoothcartesian}
Assume $n\geq6$ and $k\leq n-3$. Then the square
\[
 \begin{tikzcd}
 T_n^\diff(K)\ar[r]\ar[d] & T_n(K)\ar[d]\\
 \map(K,BO)\ar[r,"J"'] & \map(K,BG)
 \end{tikzcd}
\]
is homotopy cartesian. In particular $T_n^\diff(K;\xi)\simeq T_n(K;J\xi)$.
\end{proposition}

Let $(W;\partial_0W,\partial_1W)$ be a simple Poincar\'e triad with a given compatible smooth structure  on $\partial_0W$. 
Suppose $\partial_1W\to W$ induces isomorphisms on path components and fundamental groups. 
In surgery dimensions the $\pi$-$\pi$ theorem \cite[\S2.2, pp.~242--243]{gkw} implies that the map
\begin{equation}\label{eq:pipi}
 \mathcal S^b(W\operatorname{\ rel}\partial_0W)
 \rightarrow
 R_G^O(\nu_W\operatorname{\ rel}\partial_0W)
\end{equation}
from smooth block structures to stable vector-bundle reductions is an equivalence.

Here, $\nu_W:W\to BG$ classifies the stable Spivak normal fibration, and
\[
 R_G^O(\nu_W)=\hofib_{\nu_W}
 \bigl(\map(W,BO)\xrightarrow{J}\map(W,BG)\bigr).
\]
A point of $R_G^O(\nu_W)$ consists of a stable vector bundle over $W$ together with an identification of its underlying stable spherical fibration with $\nu_W$. The target of \eqref{eq:pipi} is the homotopy fiber of the restriction map $R_G^O(\nu_W)\to R_G^O(\nu_W|_{\partial_0W})$ at the reduction determined by the smooth structure on $\partial_0W$.

\begin{remark}\label{rem:reductionspace}
If $R_G^O(\nu_W\operatorname{\ rel}\partial_0W)$ is non-empty, a choice of basepoint $r_0$ gives a homotopy equivalence
\[
 R_G^O(\nu_W\operatorname{\ rel}\partial_0W)
 \simeq\map_*(W/\partial_0W,G/O),
\]
carrying $r_0$ to the constant map. Here $G/O=\hofib(J:BO\to BG)$ and the mapping space is based. The equivalence follows by translation using the infinite loop structures. When $\partial_0W$ is empty, we interpret $W/\partial_0W$ as $W_+$, so the right side is $\map(W,G/O)$.
\end{remark}

\begin{proof}[Proof of Proposition \ref{prop:smoothcartesian}]
Fix a Poincar\'e thickening $K\simeq P$ and give $P$ the simple structure transported from $K$. By weak transversality, $\pi_1(\partial P)\to\pi_1(P)$ is an isomorphism. There is then a unique compatible simple structure on $\partial P$ making $(P,\partial P)$ a simple Poincar\'e pair.

The homotopy fiber of the upper horizontal map at $P$ is the space of smooth block structures on this pair, where we allow the boundary structure to vary and retain the given equivalence from $K$. On the other hand, the homotopy fiber of the lower horizontal map at the stable tangent class of $P$ is the space of stable vector bundle reductions of its tangent spherical fibration. Taking inverses, we identify the latter with the space of reductions of the normal fibration.

With these identifications the map of homotopy fibers is just \eqref{eq:pipi} with $\partial_0P=\varnothing$ and $\partial_1P=\partial P$. The same argument applies relative to a parameter boundary, which we take to be $\partial_0$. We infer that the square is homotopy cartesian. The last assertion follows by taking homotopy fibers over $\xi$.
\end{proof}

\begin{corollary}\label{cor:smoothstable}
There is an equivalence
\[
 T_\infty^\diff(K)\simeq\map(K,BO).
\]
Consequently,  the fiber in Theorem \ref{thm:smooth} is the homotopy fiber of smooth stabilization.
\end{corollary}

\begin{proof}[Proof of Corollary \ref{cor:smoothstable}]
Take the homotopy colimit of the squares of Proposition \ref{prop:smoothcartesian} with respect to suspension. The resulting square is homotopy cartesian, since filtered homotopy colimits commute with finite homotopy limits. By Corollary \ref{cor:stable} the right vertical map is an equivalence, so the left vertical map is one as well. This recovers the stable smooth classification used in \cite[thm.~4.2]{aouina}.
\end{proof}

With respect to the identifications of Corollaries \ref{cor:stable} and \ref{cor:smoothstable}, the square of Proposition \ref{prop:smoothcartesian} takes the form
\begin{equation}\label{eq:stabilizationcartesian}
 \begin{tikzcd}
 T_n^\diff(K)\ar[r]\ar[d] & T_n^\pd(K)\ar[d]\\
 T_\infty^\diff(K)\ar[r] & T_\infty^\pd(K),
 \end{tikzcd}
\end{equation}
where $T_m^\pd(K)=T_m(K)$ and the vertical maps are stabilization. The lower horizontal map corresponds to postcomposition with $J:BO\to BG$. In particular, the $\pi$--$\pi$ theorem identifies the homotopy fiber of smooth stabilization at $\xi$ with that of Poincar\'e stabilization at $J\xi$. In the range of Theorem \ref{thm:main} it follows that $\xi$ is realized by a smooth block $n$-thickening if and only if $o_n(J\xi)=0$.

\subsection{Smooth compression}

By Proposition \ref{prop:smoothcartesian} the smooth case of Theorem \ref{thm:main} follows formally with connectivity $2n-3k-3$. Using Hodgson's relative embedding theorem we will improve this estimate by one dimension. The twisted dualizing spectrum $C$ is the same as before.

Forgetting the smooth structure and the vector-bundle reduction, followed by $\rho$, defines
\[
 \rho_\diff:T_n^\diff(K;\xi)\rightarrow\Real_H(C).
\]

\begin{proposition}\label{prop:rhoDiff}
The map $\rho_\diff:T_n^\diff(K;\xi)\to\Real_H(C)$ is $(2n-3k-2)$-connected.
\end{proposition}
\begin{proof}
We follow the proof of Proposition \ref{prop:rhoPD}. By Proposition \ref{prop:smoothcartesian}, the sectioned Poincar\'e $(n+1)$-thickening may be taken to be smooth relative to the prescribed faces. We now appeal to Hodgson's relative embedding theorem \cite[thm.~7.14]{aouina} in place of the relative Poincar\'e embedding theorem. For a $j$-parameter problem the connectivity requirement is
\[
 n-k-1\geq 2(k+j)-(n+j)+1,
\]
or equivalently $j\leq 2n-3k-2$.

The remainder of the argument proceeds as in Proposition \ref{prop:rhoPD}, using Proposition \ref{prop:smoothcartesian} once more to obtain the smooth lift. We leave the details to the reader.
\end{proof}

The smooth version of Theorem \ref{thm:main} is as follows.

\begin{theorem}\label{thm:smooth}
Assume $n\geq6$, $k\leq n-3$, and $2n-3k-2\geq0$. Then $T_n^\diff(K;\xi)$ is non-empty if and only if $o_n(J\xi)=0$. Given $\beta\in T_n^\diff(K;\xi)$, there is a based $(2n-3k-2)$-connected map
\[
 T_n^\diff(K;\xi)\rightarrow
 \Omega^\infty\bigl(\Quad_H(C)_{hC_2}\bigr).
\]
\end{theorem}

\begin{proof}[Proof of Theorem \ref{thm:smooth}]
By Proposition \ref{prop:rhoDiff} and Theorem \ref{thm:realization}, the maps $\rho_\diff$ and $\kappa$ are $(2n-3k-2)$- and $(2n-3k-1)$-connected, respectively. In particular, $\kappa\rho_\diff$ is $(2n-3k-2)$-connected. As in the proof of Theorem \ref{thm:main}, the target is non-empty if and only if $o_n(J\xi)=0$, by Lemma \ref{lem:quadraticobstruction} and \eqref{eq:obstructiongroup}. This proves the existence assertion. For the second assertion, subtract the section corresponding to $\beta$ and apply Lemma \ref{lem:algebra}.
\end{proof}

\subsection{Relation to Aouina's theorem}\label{subsec:aouina}
Aouina \cite[thm.~B]{aouina} describes the homotopy fibers of the suspension map for smooth thickenings. Let $\alpha=(N,f)$ be a smooth $(n+1)$-thickening of $K$ which compresses to dimension $n$, and let $\xi_{n+1}=f^*TN$. Then there is a $(2n-3k-2)$-connected map
\[
 \hofib_\alpha\bigl(T_n^{\diff}(K)\xrightarrow{E}T_{n+1}^{\diff}(K)\bigr)
 \rightarrow\Omega\operatorname{sec}^{\mathrm{st}}
 (E_{\xi_{n+1}}\rightarrow K\times K),
\]
where $E$ denotes suspension.
The fiber of $E_{\xi_{n+1}}$ at $(x,y)$ is
\[
 S^{\xi_{n+1}}_x\smsh\operatorname{Path}_K(x,y)_+,
\]
where $\operatorname{Path}_K(x,y)$ denotes the space of paths from $x$ to $y$ and the subscript $+$ means that a disjoint basepoint has been added.

For a chosen compression of $\alpha$, put $\xi_n=\xi_{n+1}-\eps$, where $\eps$ denotes a trivial line, and $L=S^{\xi_n}$. The twisted dualizing spectrum $C$ in Theorem \ref{thm:smooth} is $D_H\smsh L$.

Let $\Gamma_n$ be the spectrum of sections of the parametrized spectrum on $K\times K$ whose fiber at $(x,y)$ is
\[
 S^{\xi_n}_x\smsh\Sigma^\infty(\operatorname{Path}_K(x,y)_+).
\]
Using a topological group model for the path fibration, we have
\[
 \Gamma_n\simeq\bigl(L\smsh\Sph[H]\bigr)^{h(H\times H)}.
\]
Here the first factor acts on $L$, and $(g,h)$ acts on the group-ring factor by $x\mapsto gxh^{-1}$. Taking homotopy fixed points first with respect to the second factor and then with respect to the first, we obtain
\[
 \Gamma_n\simeq(L\smsh D_H)^{hH}\simeq\Quad_H(C),
\]
by Lemma \ref{lem:algebra}(ii)  (cf.~\cite[lem.~6.1--6.2, cor.~6.3]{aouina}). 

Since $\xi_{n+1}=\xi_n+\eps$, the corresponding section spectrum satisfies $\Gamma_{n+1}\simeq\Sigma\Gamma_n$. Consequently
\begin{equation}\label{eq:aouinasections}
 \Omega\operatorname{sec}^{\mathrm{st}}(E_{\xi_{n+1}}\to K\times K)
 \simeq\Omega\Omega^\infty\Gamma_{n+1}
 \simeq\Omega^\infty\Quad_H(C).
\end{equation}
This accounts for the loop in Aouina's theorem, since we have passed from tangent dimension $n+1$ to tangent dimension $n$. Note that the above identifications do not require a dimension restriction.

The target in Theorem \ref{thm:smooth} is obtained by taking $C_2$-homotopy orbits of $\Quad_H(C)$ before applying $\Omega^\infty$.

\subsection{Smooth embeddings}

Let $M$ be a closed connected smooth manifold of dimension $k$. Write $E^b(M,D^n)$ for the space of smooth block embeddings of $M$ in the interior of $D^n$ \cite[\S2.2]{gkw}. Taking tubular neighborhoods defines a map
\begin{equation}\label{eq:blockembeddingcomparison}
 E^b(M,D^n)\rightarrow ET(M,D^n).
\end{equation}
Since $M$ is closed, the target is also the space of codimension $n-k$ Poincar\'e embeddings of $M$ in $D^n$. For $n\geq5$ and $n-k\geq3$, the map \eqref{eq:blockembeddingcomparison} is $(2n-3k-3)$-connected. This follows from the Browder--Casson--Haefliger--Sullivan--Wall theorem \cite[thm.~11.3 relative and cor.~11.3.2]{wallsurgery}; the statement for spaces of block embeddings is given in \cite[thm.~2.2.1 and the remarks following it, p.~241]{gkw}.

\end{document}